\documentclass[pdflatex,sn-mathphys-num]{sn-jnl}
\usepackage[T1]{fontenc}
\usepackage{lmodern}
\usepackage[utf8]{inputenc}
\usepackage{amsmath,amssymb,amsthm,mathtools}
\usepackage{booktabs,graphicx,placeins,xcolor}
\let\orcidlogo\relax
\usepackage{etoolbox}
\usepackage{orcidlink}
\hypersetup{hidelinks,pdftitle={Beyond first-passage times: escape speeds, entropy selection and classification for Brownian motion},pdfauthor={Kacim Fran\c{c}ois-\'{E}lie and Alain Mazzolo}}
\numberwithin{equation}{section}
\theoremstyle{thmstyleone}
\newtheorem{theorem}{Theorem}[section]
\newtheorem{proposition}[theorem]{Proposition}
\newtheorem{lemma}[theorem]{Lemma}
\newtheorem{corollary}[theorem]{Corollary}
\theoremstyle{thmstyletwo}
\newtheorem{remark}[theorem]{Remark}
\newcommand{\PP}{\mathbb P}\newcommand{\QQ}{\mathbb Q}
\newcommand{\RR}{\mathbb R}\newcommand{\EE}{\mathbb E}
\newcommand{\dd}{\,\mathrm d}\newcommand{\ind}{\mathbf1}
\newcommand{\ent}[2]{H\!\left(#1\,\middle\Vert\,#2\right)}
\newcommand{\TV}{\mathrm{TV}}
\newcommand{\Rref}{\mathsf R}\newcommand{\Sref}{\mathsf S}
\title[Beyond first-passage times]{Beyond first-passage times: escape speeds, entropy selection and classification for Brownian motion}
\author*[1]{\fnm{Kacim} \sur{Fran\c{c}ois-\'{E}lie}%
\,\orcidlink{0009-0000-3359-1634}}
\email{kf471@cam.ac.uk}
\affil*[1]{\orgname{University of Cambridge},
\orgdiv{Department of Engineering},
\orgaddress{\postcode{CB2 1PZ}, \city{Cambridge}, \country{United Kingdom}}}
\author[2]{\fnm{Alain} \sur{Mazzolo}%
\,\orcidlink{0000-0002-1914-6515}}
\email{alain.mazzolo@cea.fr}
\affil[2]{\orgname{Universit\'e Paris-Saclay, CEA},
\orgdiv{Service d'\'Etudes des R\'eacteurs et de Math\'ematiques Appliqu\'ees},
\orgaddress{\postcode{91191}, \city{Gif-sur-Yvette}, \country{France}}}
\abstract{A defective first-passage distribution specifies the absorption-time law but leaves the
motion of forever-surviving trajectories undetermined. For Brownian motion on a half-line,
we supplement this law with the distribution of asymptotic escape speeds and use
finite-horizon relative-entropy projections to handle potentially singular constraints. Weak convergence of terminal-speed measures implies local
convergence in total variation, without uniform moment bounds, to an explicit Markov mixture
of absorbed paths and nonabsorbing escape modes. For arbitrary first-passage densities,
these mixtures exhaust the locally absolutely continuous laws preserving the reference
conditional path distributions.
With both observables prescribed, projections are independent of the constant reference
drift. For defective Brownian targets, we establish the intrinsic entropy rate for arbitrary
escape-speed measures and a universal lower bound. Intrinsic finite-horizon costs are finite
exactly when the speed measure has finite second moment.
If the speed constraint is removed, the reference drift selects the escape mode.
This gives multiscale entropy selection: type I (zero escape speed)
attains the optimal linear entropy growth for positive reference drift and the optimal
logarithmic growth at zero drift, whereas type II (escape at the magnitude of the negative
reference drift) uniquely minimizes finite full-path entropy.
Exponentially concentrated terminal constraints show that the local limit need not determine
the entropy rate. Bessel escape mixtures of dimension $d>2$ share first-passage and escape-speed
data and linear rates, yet at zero reference drift dimension three uniquely minimizes
the logarithmic coefficient within this family.}
\begin{document}
\maketitle

\section{Introduction}

The distribution of the first time at which a stochastic process reaches an absorbing boundary is a fundamental descriptor of its dynamics. However, a first-passage distribution does not determine the law of the underlying trajectories. This limitation is particularly apparent when the first-passage distribution is defective: some trajectories never reach the boundary, and although their total probability is determined by the missing mass of the distribution, their subsequent motion remains unspecified. The purpose of this paper is to characterize this missing information and to investigate how relative-entropy minimization selects particular path laws among those sharing a prescribed first-passage distribution.

We consider one-dimensional Brownian motion started at zero and stopped upon reaching a fixed upper boundary $a>0$. For a constant drift $\mu\in\mathbb R$, let $\mathbb P_\mu$ denote the law of $X_t=\mu t+W_t$, stopped at the first-passage time $\tau=\inf\{t\geq0:X_t=a\}$, where $W$ is standard Brownian motion and $X_t=a$ for $t\geq\tau$. We denote its first-passage density by $f_\mu$. When $\mu\geq0$, absorption occurs almost surely, whereas for $\mu<0$ the probability of eventual absorption is $e^{2a\mu}<1$.

Throughout most of the paper, the prescribed first-passage distribution is that of a Brownian motion with drift $\nu=-k<0$, where $k>0$. We write
\begin{equation}
p=\mathbb P_{-k}(\tau<\infty)=e^{-2ak},
\qquad
c=\mathbb P_{-k}(\tau=\infty)=1-p.
\label{eq:intro-pc}
\end{equation}
The parameter $\mu$ will denote the drift of the Brownian reference law used in the entropy-minimization problem, and need not coincide with the target drift $\nu$. Thus, the target determines the prescribed first-passage distribution, whereas the reference determines the relative-entropy cost.

To describe trajectories that survive forever,
we introduce their \emph{asymptotic escape speed}
\begin{equation}
K=\lim_{t\to\infty}\frac{a-X_t}{t},
\qquad \text{on }\{\tau=\infty\},
\label{eq:intro-speed}
\end{equation}
whenever this limit exists and is finite. A positive value $K=\kappa$ corresponds to linear escape away from the boundary at speed $\kappa$, whereas $K=0$ allows sublinear escape. For a probability law $\mathbb Q$ on the space of continuous stopped paths, under which $K$ exists and is finite almost surely on survival, we define its \emph{survivor measure} by
\begin{equation}
m(B)=\mathbb Q(\tau=\infty,K\in B),
\qquad B\subseteq[0,\infty).
\label{eq:intro-survivor}
\end{equation}
If $\mathbb Q$ has the prescribed first-passage density $f_{-k}$, then $m$ has total mass $c$, and $m/c$ is the conditional distribution of escape speeds among trajectories that survive forever. Prescribing $m$ therefore supplements the first-passage distribution with information about the long-time behavior of surviving paths.

The relevance of this distinction was already illustrated by the diffusions constructed in \cite{Mazzolo}. Besides the canonical Brownian process, that work identified a \emph{type-I} diffusion, whose surviving trajectories escape sublinearly, and a family of \emph{type-II} diffusions, whose survivors escape at a positive asymptotic speed. Although these processes share the same first-passage distribution, their surviving trajectories exhibit different long-time behaviors. We recover these examples within a common framework and extend them to arbitrary distributions of escape speeds.

For completeness, we recall the explicit type-I and type-II drifts in the present
parameterization. For $x<a$ and $t>0$, they are (with $\kappa>0$ for type II):

\begin{align}
 b_{\mathrm I}(x,t)
 &=\frac{kp e^{kx-k^2t/2}-c/a}
 {p e^{kx-k^2t/2}+c(a-x)/a},\label{eq:intro-typeI}\\
 b_{\mathrm{II},\kappa}(x,t)
 &=\frac{kp e^{kx-k^2t/2}
 -c\kappa e^{-\kappa^2t/2}\cosh(\kappa(a-x))/\sinh(\kappa a)}
 {p e^{kx-k^2t/2}
 +c e^{-\kappa^2t/2}\sinh(\kappa(a-x))/\sinh(\kappa a)},
 \quad\kappa>0.\label{eq:intro-typeII}
\end{align}
Both are used as the drift in $\mathrm dX_t=b(X_t,t)\dd t+\mathrm dW_t$ until absorption.
The type-I survivor is the image under $x\mapsto a-x$ of a three-dimensional
Bessel process and has zero linear escape speed. The type-II survivor escapes
leftwards at speed $\kappa$, the magnitude of the negative constant reference
drift in the original construction. The special choice $\kappa=k$ in
\eqref{eq:intro-typeII} yields the constant canonical drift $-k$.
Thus the previously constructed processes differ not in their absorption-time
laws but in the motion of paths never absorbed.

Prescribing both the first-passage distribution and the asymptotic escape-speed distribution directly at infinite horizon may lead to singular constraints relative to a Brownian reference law. Indeed, under $\mathbb P_\mu$ with $\mu\geq0$, eternal survival has probability zero, whereas for $\mu<0$, surviving paths have the deterministic escape speed $|\mu|$. To avoid this difficulty, we formulate an entropy-minimization problem at a finite horizon
$T>0$.

Let $\mathcal F_T$ denote the $\sigma$-field generated by the stopped process up to time $T$. On the event $\{\tau>T\}$, we introduce the terminal speed
\[
V_T=\frac{a-X_T}{T}.
\]
The finite-horizon observation $Y_T$ records the absorption time $\tau$ if $\tau\leq T$, and the terminal speed $V_T$ otherwise. We prescribe the first-passage density $f_{-k}$ on $(0,T]$ and an unnormalized terminal-speed density $q_T$ of total mass $S_{-k}(T)=\mathbb P_{-k}(\tau>T)$.

Among all path laws on $\mathcal F_T$ satisfying these constraints, we minimize the relative entropy $H(\mathbb Q\|\mathbb P_{\mu,T})$, where
$\mathbb P_{\mu,T}
=\mathbb P_\mu|_{\mathcal F_T}$. Under the appropriate finite-entropy condition, the resulting \emph{information projection} is unique and preserves the conditional path laws of the reference given $Y_T$. We investigate the limiting behavior of these projections on each fixed time interval as $T\to\infty$.

The limiting processes admit a particularly simple representation in terms of nonabsorbing escape modes. For each $\kappa\geq0$, let $\mathbb R_\kappa$ denote the nonabsorbing law obtained through the corresponding Brownian Doob transform, whose trajectories have asymptotic escape speed $\kappa$. These laws are closely related to three-dimensional Bessel processes, as detailed in Section \ref{sec:limit}. For any finite measure $m$ on $[0,\infty)$ with total mass $c$, define
\begin{equation}
\mathbb Q_m
=
p\mathbb P_k
+
\int_{[0,\infty)}
\mathbb R_\kappa\,m(\dd\kappa).
\label{eq:intro-mixture}
\end{equation}
Here $\mathbb P_k$ is the law of a Brownian motion with positive drift $k$, stopped at the boundary. 
The explicit Brownian first-passage densities satisfy
the identity
\[
f_{-k}(s)=e^{-2ak}f_k(s)=pf_k(s),
\qquad s>0.
\]
This relation, known in statistical physics as first-passage
duality~\cite{KrapivskyRedner2018}, means that the hitting-time distribution
for drift $-k$, conditional on eventual absorption,
coincides with that for drift $k$.
This identity ensures that the absorbed component has the prescribed first-passage density, while by construction the nonabsorbing component has survivor measure $m$. In particular, the choices $m=c\delta_0$, $m=c\delta_\kappa$ with $\kappa>0$, and $m=c\delta_k$ recover the type-I, type-II, and canonical Brownian processes, respectively. 

Our main results are the following.

\begin{enumerate}

\item[(i)]
\textbf{Local convergence of entropy projections
(Theorem \ref{th:selection}).}
If the prescribed terminal-speed measures $q_T(v)\dd v$ converge weakly to a finite measure $m$ of total mass $c$, the corresponding entropy projections converge in total variation on every fixed time interval to the law $\mathbb Q_m$ defined in \eqref{eq:intro-mixture}. This convergence requires no uniform moment bounds on the terminal-speed measures or moment assumptions on their limit and allows arbitrary distributions of asymptotic escape speeds.

\item[(ii)]
\textbf{Classification of bridge-preserving
path laws (Theorem \ref{th:classification}).}
We extend the construction to an arbitrary, possibly defective, first-passage density $g$. We prove that the locally absolutely continuous laws whose finite-horizon likelihoods are measurable with respect to $Y_T$ for every $T>0$ are precisely the mixtures
\[
\mathbb Q_{g,m}
=
\mathbb P^g
+
\int_{[0,\infty)}
\mathbb R_\kappa\,m(\dd\kappa),
\]
where $\mathbb P^g$ is the measure obtained by mixing Brownian first-passage bridges according to $g$, and $m$ has total mass $1-\int_0^\infty g(s)\dd s$. These laws are Markovian and are uniquely determined, within this class, by their first-passage and survivor-speed distributions. For $g=f_{-k}$, they coincide with the limits
obtained in (i).
The time-homogeneous members of this class
are exactly the mixtures
$w\,\mathbb P_\kappa+(1-w)\,\mathbb R_\kappa$,
with $\kappa\ge0$ and $w\in[0,1]$
(Proposition~\ref{prop:homogeneous-class}).
For the specific target $g=f_{-k}$, the canonical
Brownian law $\mathbb P_{-k}$ is the only
time-homogeneous member
(Proposition~\ref{prop:homogeneous}).

\item[(iii)]
\textbf{Independence of the Brownian reference
drift (Theorem \ref{prop:reference-independent}).}
When both the first-passage and terminal-speed distributions are prescribed, the finite-horizon entropy projections, and hence their limits, are independent of the constant drift $\mu$ of the Brownian reference. This follows from the drift independence of the conditional Brownian path laws given $Y_T$. The minimizing law is therefore determined by the prescribed constraints, although its relative-entropy cost still depends on the reference drift. 

\item[(iv)]
\textbf{Entropy growth, universal lower bounds, and terminal precision
(Proposition~\ref{th:cost}, Theorems~\ref{th:intrinsic-rate} and~\ref{th:general-rate}).}
We first give sufficient conditions for the convergence of finite-horizon projection
costs, then establish the intrinsic entropy rate for every escape-speed measure $m$:
\begin{equation}\label{eq:intro-rate}
\lim_{T\to\infty}\frac1T
H\left(\QQ_m|_{\mathcal F_T}\,\middle\Vert\,\PP_\mu|_{\mathcal F_T}\right)
=\frac12\int_{[0,\infty)}(\mu+\kappa)^2\,m(\dd\kappa),
\end{equation}
allowing the value $+\infty$. The intrinsic costs are finite at every positive horizon if and only if $m$ has finite second moment. The right-hand side is also a universal lower bound
for the lower asymptotic entropy rate of any stopped path law with the same survivor-speed
measure (Proposition~\ref{prop:universal}), without a Markov or bridge-preservation
assumption. Thus $\QQ_m$ attains this bound, although other path laws may do so too.
The rate of arbitrary finite-horizon projections need not be determined by their local
limit: exponentially concentrated terminal-speed constraints can select the same law
while incurring an additional entropy rate, as in~\eqref{eq:excess-rate}.
Even at equal rates, the unscaled costs need not converge to the entropy of the limiting law.

\item[(v)]
\textbf{Multiscale entropy selection under a first-passage-only
constraint (Proposition \ref{prop:free-limit} and Section~\ref{sec:fullrate}).}
When the terminal-speed distribution is left unconstrained, the reference drift re-enters the selection mechanism. For the defective target first-passage density $f_{-k}$, the projections converge locally to
\[
\begin{cases}
\mathbb Q_{c\delta_0}, & \mu\geq0,\\[2mm]
\mathbb Q_{c\delta_{|\mu|}}, & \mu<0.
\end{cases}
\]
Thus, nonnegative references select type I, whereas negative references select type II.
The variational interpretation depends on the sign of the reference drift: for $\mu>0$,
type I attains the optimal linear entropy growth rate $c\mu^2/2$; at $\mu=0$, it attains the
optimal logarithmic growth rate $c/2$ despite infinite full entropy. For $\mu<0$, type II
is the unique minimizer of finite full-path relative entropy. Optimality of the linear rate
alone does not imply uniqueness among all compatible path laws.

\item[(vi)]
\textbf{Limits of identification
(Proposition \ref{prop:bessel-counter}
and equation \eqref{eq:perturbation}).}
Finally, we construct explicit counterexamples showing that the joint distribution of first-passage time and asymptotic escape speed does not, in general, determine the path law. Distinct processes may share these observables even when they attain the same minimal entropy growth rate or have finite full-path relative entropy. These examples distinguish the uniqueness of entropy projections from the identification of a process by its prescribed observables.
At zero reference drift, the logarithmic entropy growth coefficients can distinguish Bessel escape mixtures despite identical observables and vanishing linear rates. Dimension three is the unique logarithmic minimizer within this family (Remark~\ref{rem:bessel-family}).
\end{enumerate}

The conditioning framework of Baudoin \cite{Baudoin} and the absorbing-boundary constructions of Monthus and Mazzolo~\cite{MonthusMazzolo} and Mazzolo~\cite{Mazzolo} provide the closest context for the present problem. Related conditioning problems were investigated in \cite{FrancoisElieMazzolo}, while Brownian first-passage duality and drift-independent conditioned trajectories were studied in \cite{KrapivskyRedner2018,LarmierMazzoloZoia2019}.

Our variational approach builds on Csisz\'ar's information projection \cite{Csiszar75} and is related to the entropic formulation of the Schr\"odinger problem \cite{Follmer88,Leonard14}. The limiting processes are described through Doob transforms \cite{Doob57,Doob84}. Related entropy-minimization problems with absorbing or vanishing particles appear in unbalanced and spatio-temporal Schr\"odinger bridges \cite{CGP22,EMG24}. Our classification also connects with the theory of bridges and reciprocal processes \cite{BenjaminiLee,Fitzsimmons,LRZ,
HildebrandtRoelly}. A key distinction is that our classification concerns laws preserving the conditional Brownian path distributions, rather than all processes sharing a prescribed first-passage law.

The paper is organized as follows. Section~\ref{sec:projection} introduces the finite-horizon
entropy projections, and Section~\ref{sec:limit} establishes their local convergence and
classifies the bridge-preserving path laws. Section~\ref{sec:family} studies their Markovian
dynamics and time-homogeneous members. Section~\ref{sec:cost} establishes the intrinsic
entropy rate, its universal lower bound, and the price of terminal precision.
Section~\ref{sec:selection} develops the multiscale variational interpretation of
first-passage-only conditioning, distinguishing linear growth, logarithmic growth and
finite full-path entropy. Section~\ref{sec:limits} examines the limits of identification
and shows how a finer entropy scale can distinguish laws with equal linear rates.

\section{\texorpdfstring{Finite-horizon projections with survivor-speed constraints}{Finite-horizon projections with survivor-speed constraints}}\label{sec:projection}

A defective first-passage distribution leaves the
motion of the surviving trajectories unspecified.
How can this missing information be incorporated
into a finite-horizon entropy projection?
We address this question by introducing the
terminal speed of the surviving trajectories
as a second observable. 

\subsection{Path space and the missing information on survival}
We work on the canonical space of continuous paths started at zero and stopped upon reaching
$a>0$, with coordinate process $X$, natural $\sigma$-fields $\mathcal F_t$, and
$\mathcal F_\infty=\sigma(\bigcup_{t\ge0}\mathcal F_t)$. Under $\PP_\mu$, the coordinate
has the law of $\mu t+W_t$ stopped at
$\tau=\inf\{t\ge0:X_t=a\}$. In particular $X_t=a$ after absorption. We write
$\PP_{\mu,T}=\PP_\mu|_{\mathcal F_T}$ and use the same convention for other laws.

The finite first-passage density and its total mass are
\begin{equation}\label{eq:fpt}
f_\mu(s)=\frac{a}{\sqrt{2\pi s^3}}
\exp\!\left[-\frac{(a-\mu s)^2}{2s}\right],\qquad
\int_0^\infty f_\mu(s)\dd s=
\begin{cases}1,&\mu\ge0,\\e^{2a\mu},&\mu<0.\end{cases}
\end{equation}
More generally, $f_\mu(u\mid x)$ denotes the density of $\tau$ for the process started
at $x<a$, that is, \eqref{eq:fpt} with $a$ replaced by $a-x$; thus $f_\mu(s)=f_\mu(s\mid0)$.
Unless otherwise specified, the target drift is fixed at
$\nu=-k<0$. We set $p=e^{-2ak}$, $c=1-p$, and, for every drift $\mu\in\mathbb R$,
$S_\mu(T)=\PP_\mu(\tau>T)=1-\int_0^T f_\mu(s)\dd s$; in particular $S_\nu(T)\downarrow c$.

For laws under which a finite escape speed exists almost surely on survival, define
\begin{equation}\label{eq:Y}
Y=\begin{cases}\tau,&\tau<\infty,\\
(\infty,K),\quad K=\displaystyle\lim_{t\to\infty}\frac{a-X_t}{t},&\tau=\infty.
\end{cases}
\end{equation}
This is an observable on the disjoint union
$(0,\infty)\sqcup(\{\infty\}\times[0,\infty))$. Its survivor measure is
$m(B)=\QQ(\tau=\infty,K\in B)$; when its mass is $c>0$, the conditional speed law is $m/c$.
On eternal survival, $K=0$ means that $a-X_t=o(t)$, without requiring $a-X_t\to\infty$. We do not record the artificial zero
distance of a stopped path as an escape speed.

Under $\PP_\mu$, survival has zero probability if $\mu\ge0$. If $\mu<0$, the Brownian
strong law gives $K=|\mu|$ on survival, so the survivor measure is
$(1-e^{2a\mu})\delta_{|\mu|}$. A different prescribed $m$ can therefore be singular
relative to the reference data. To retain a finite-horizon entropy problem we use instead

\begin{equation}\label{eq:YT}
Y_T=\begin{cases}\tau,&\tau\le T,\\
(\star,V_T),\quad V_T=(a-X_T)/T,&\tau>T.
\end{cases}
\end{equation}
The symbol $\star$ marks survival only until $T$; these paths may still be absorbed later.

\subsection{The terminal reference measure}
The killed transition density is
\begin{equation}\label{eq:killed}
p_\mu(u;x,z)=\frac{e^{\mu(z-x)-\mu^2u/2}}{\sqrt{2\pi u}}
\left[e^{-(z-x)^2/(2u)}-e^{-(2a-z-x)^2/(2u)}\right],\quad x,z<a.
\end{equation}

Reflection gives the difference of Gaussians, and the exponential factor introduces the
constant drift. Since $z=a-vT$ has absolute Jacobian $T$, the unnormalized survivor-speed
density from zero is

\begin{align}
\sigma_{\mu,T}(v)
&=T p_\mu(T;0,a-vT)\nonumber\\
&=\frac{2T}{\sqrt{2\pi T}}e^{\mu a-a^2/(2T)}\sinh(av)
e^{-T(\mu+v)^2/2},\qquad v>0.\label{eq:sigma}
\end{align}
Indeed the reflected terms become
$2e^{-a^2/(2T)-v^2T/2}\sinh(av)$.
The integral of \eqref{eq:sigma} is $S_\mu(T)$, not one. For each fixed $v>0$,
\begin{equation}\label{eq:pointwise-rate}
-T^{-1}\log\sigma_{\mu,T}(v)\longrightarrow\tfrac12(\mu+v)^2.
\end{equation}
The boundary factor $\sinh(av)$ is negligible in this pointwise limit, but it will matter
for terminal windows shrinking exponentially towards zero.

Both reference densities depend on the drift through an explicit exponential factor:
\begin{equation}\label{eq:drift-factorization}
\begin{split}
f_\mu(s)&=f_0(s)\exp\{\mu a-\mu^2s/2\},\\
\sigma_{\mu,T}(v)&=\sigma_{0,T}(v)
\exp\{\mu(a-Tv)-\mu^2T/2\}.
\end{split}
\end{equation}

\subsection{Entropy projection and independence of the reference drift}

For probability measures on the same measurable space, set the entropy cost  $\ent{Q}{P}=\EE_Q\log(\mathrm dQ/\mathrm dP)$
if $Q\ll P$, and $+\infty$ otherwise.

We shall repeatedly use the data processing inequality:
for any measurable observable $Y$,
\[
\ent{Q_Y}{P_Y}\le \ent{Q}{P},
\]
where $Q_Y$ and $P_Y$ denote the laws of $Y$
under $Q$ and $P$, respectively.
In particular, for two sub-$\sigma$-fields
$\mathcal G_1\subseteq\mathcal G_2$,
\[
\ent{Q|_{\mathcal G_1}}{P|_{\mathcal G_1}}
\le
\ent{Q|_{\mathcal G_2}}{P|_{\mathcal G_2}}.
\]

We first recall the elementary projection mechanism
in the form needed here.
It is a case of Csisz\'ar's $I$-projection,
together with its Pythagorean
identity~\cite{Csiszar75}; we include the short proof
to fix the extended-value convention.

\begin{proposition}\label{prop:projection}
Let $(\Omega,\mathcal F)$ be a standard Borel space,
such as the stopped path space (a Borel subset of
$C([0,\infty),\mathbb R)$), and let $P$ be a
probability measure on it.
Let $Z:\Omega\to E$ be a measurable map into
another standard Borel space $(E,\mathcal E)$, and let $\eta$ be a probability measure on it. If $\eta\ll P_Z$ and
$\ent{\eta}{P_Z}<\infty$, the unique minimizer of $\ent{Q}{P}$ subject to $Q_Z=\eta$ is
\[
\frac{\dd Q^*}{\dd P}=\frac{\dd\eta}{\dd P_Z}(Z).
\]
We call this minimizer the entropy projection. Its cost is $\ent{\eta}{P_Z}$, and every compatible $Q$ satisfies
$\ent{Q}{P}=\ent{Q^*}{P}+\ent{Q}{Q^*}$, in the extended sense.
\end{proposition}
\begin{proof}
Write $r=\dd\eta/\dd P_Z$. For $Q\ll P$ with $Q_Z=\eta$, the Radon--Nikodym
chain rule for regular conditional probabilities gives, $Q$-almost surely,
\[
\frac{\dd Q}{\dd P}(\omega)
=r(Z(\omega))
\left.\frac{\dd Q(\cdot\mid Z=z)}{\dd P(\cdot\mid Z=z)}(\omega)
\right|_{z=Z(\omega)}.
\]
Taking the $Q$-expectation of the logarithm and disintegrating relative to $Z$ yields
\[
\ent{Q}{P}=\ent{\eta}{P_Z}
+\int\ent{Q(\cdot\mid Z=z)}{P(\cdot\mid Z=z)}\,\eta(\dd z).
\]
The second term is nonnegative and vanishes exactly when the conditional path laws agree
for $\eta$-almost every $z$. Thus $\dd Q^*/\dd P=r(Z)$ is the unique minimizer, of cost
$\ent{\eta}{P_Z}$. Disintegration relative to $Q^*$ gives
$\ent{Q}{P}=\ent{Q^*}{P}+\ent{Q}{Q^*}$; the identities extend to infinite costs
by the usual extended-value convention. If $Q\not\ll P$, then $Q\not\ll Q^*$ since
$Q^*\ll P$, so both sides of the Pythagorean identity are infinite.
\end{proof}

Prescribe $f_\nu(s)\dd s$ for absorption by $T$ and a survivor density $q_T(v)\dd v$
of mass $S_\nu(T)$. We assume for this projection problem that the cost below is finite. Proposition~\ref{prop:projection}
gives a unique law $\QQ_T^*$ on $\mathcal F_T$, with

\begin{equation}\label{eq:finite-density}
\frac{\dd\QQ_T^*}{\dd\PP_{\mu,T}}
=\frac{f_\nu(\tau)}{f_\mu(\tau)}\ind_{\{\tau\le T\}}
+\frac{q_T(V_T)}{\sigma_{\mu,T}(V_T)}\ind_{\{\tau>T\}},
\end{equation}
and minimum cost
\begin{equation}\label{eq:finite-cost}
I_T:= \ent{\QQ_T^*}{\PP_{\mu,T}}=\int_0^T f_\nu(s)\log\frac{f_\nu(s)}{f_\mu(s)}\dd s
+\int_0^\infty q_T(v)\log\frac{q_T(v)}{\sigma_{\mu,T}(v)}\dd v.
\end{equation}
Here and below $0\log0=0$. Constraints at different horizons need not be compatible
restrictions of a single path law.

\begin{theorem}\label{prop:reference-independent}
For fixed finite-horizon data $(f_\nu|_{(0,T]},q_T)$ with finite projection cost
for some constant reference drift, the cost is finite for every constant reference
drift, and the law
$\QQ_T^*$ is independent of the constant reference drift $\mu$.
\end{theorem}

\begin{proof}
We first show that finiteness of the cost does not depend on $\mu$. By
\eqref{eq:drift-factorization}, $\log(f_\mu/f_0)$ is affine in $s$ and
$\log(\sigma_{\mu,T}/\sigma_{0,T})$ is affine in $v$; the former is bounded on $(0,T]$.
Suppose the cost is finite for some $\mu_0$. Set
$\eta(\dd v)=q_T(v)\dd v/S_\nu(T)$ and
$\rho(\dd v)=\sigma_{\mu_0,T}(v)\dd v/S_{\mu_0}(T)$; then
$\ent{\eta}{\rho}<\infty$. Since $(\mu_0+v)^2\ge v^2/2-\mu_0^2$,
$\int e^{Tv^2/8}\dd\rho<\infty$ by \eqref{eq:sigma}. The entropy inequality
$\int g\dd\eta\le\ent{\eta}{\rho}+\log\int e^g\dd\rho$, applied first
to $g_n(v)=\min\{Tv^2/8,n\}$ and then by monotone convergence, yields
$\int v^2q_T(v)\dd v<\infty$. Hence both affine
log-ratios are integrable against the prescribed data, and the cost is finite for every
$\mu$.

Girsanov's likelihood relative to the stopped driftless reference, obtained from the
unstopped density $e^{\mu W_T-\mu^2T/2}$ by optional stopping at the bounded time
$T\wedge\tau$, is
\[
\frac{\dd\PP_{\mu,T}}{\dd\PP_{0,T}}
=\exp\{\mu X_T-\tfrac12\mu^2(T\wedge\tau)\}.
\]
On $\{\tau\le T\}$ we have $X_T=a$ and $T\wedge\tau=\tau$; on $\{\tau>T\}$
we have $X_T=a-TV_T$ and $T\wedge\tau=T$. Hence this positive likelihood is a
function of $Y_T$ alone. By Bayes' formula, for every bounded path functional $F$,
\[
\EE_{\mu}[F\mid Y_T]
=\frac{\EE_0[F\exp\{\mu X_T-\mu^2(T\wedge\tau)/2\}\mid Y_T]}
{\EE_0[\exp\{\mu X_T-\mu^2(T\wedge\tau)/2\}\mid Y_T]}
=\EE_0[F\mid Y_T].
\]
Thus all constant-drift references have identical conditional path laws given $Y_T$.
Proposition~\ref{prop:projection} shows that prescribing the same marginal law of $Y_T$
produces the same minimizing path law.

For completeness, the cancellation may be checked directly: multiplying
\eqref{eq:finite-density} by $\dd\PP_{\mu,T}/\dd\PP_{0,T}$
and using \eqref{eq:drift-factorization} on the two disjoint branches gives
\begin{equation}\label{eq:reference-free-density}
\frac{\dd\QQ_T^*}{\dd\PP_{0,T}}
=\frac{f_\nu(\tau)}{f_0(\tau)}\ind_{\{\tau\le T\}}
+\frac{q_T(V_T)}{\sigma_{0,T}(V_T)}\ind_{\{\tau>T\}},
\end{equation}
which contains no reference drift $\mu$.
\end{proof}

In particular, the projections $\QQ_T^*$ and all their limits may be computed with the
driftless reference $\PP_0$. We nevertheless keep a general $\mu$ in
Section~\ref{sec:limit}, because the likelihoods relative to $\PP_\mu$ obtained there
enter the entropy costs of Section~\ref{sec:cost}, which do depend on $\mu$
(Remark~\ref{rem:cost-reference}).

More generally, an entropy projection is unchanged by an equivalent change of reference whose
likelihood is measurable with respect to the prescribed observable, provided the projection
costs are finite. Indeed, such a change reweights the observable's marginal distribution
without altering the conditional path laws. This invariance need not hold when the observable
is coarsened, as illustrated by the first-passage-only projections in
Section~\ref{sec:selection}.

\begin{remark}[Reference-dependent value of the minimum]\label{rem:cost-reference}
Although the minimizing law is independent of $\mu$, its relative-entropy cost is not.
Changing the reference from $\PP_0$ to $\PP_\mu$ yields
\begin{equation}\label{eq:cost-reference}
\begin{split}
I_T(\mu)-I_T(0)
&=-\mu\EE_{\QQ_T^*}X_T
+\frac{\mu^2}{2}\EE_{\QQ_T^*}(T\wedge\tau)\\
&=-\mu a+\mu T\int_0^\infty vq_T(v)\dd v\\
&\quad+\frac{\mu^2}{2}\left[
\int_0^T sf_\nu(s)\dd s+TS_\nu(T)\right].
\end{split}
\end{equation}
Here the constraints, and hence $q_T$, are fixed. If the terminal-speed density is
instead optimized, its minimizer depends on $\mu$; see Section~\ref{sec:selection}.
\end{remark}

\begin{remark}[A conditioned-bridge interpretation]\label{rem:bridges}
The same cancellation appears at the level of conditioned drifts. A path conditioned
on $\tau=s$ has, for $t<s$, the first-passage bridge drift
\[
\mu+\partial_x\log f_\mu(s-t\mid x)
=\frac{a-x}{s-t}-\frac{1}{a-x},
\]
with $f_\mu(\cdot\mid x)$ as defined after \eqref{eq:fpt}; on Markovian bridges, see~\cite{FPY93}.
A path conditioned on $\{\tau>T,X_T=z\}$, $z<a$, has drift
\[
\mu+\partial_x\log p_\mu(T-t;x,z)
=\partial_x\log p_0(T-t;x,z),\qquad t<T.
\]
Thus the conditional path laws are common to all constant-drift references;
the entropy projection only changes their mixing law.

The first identity coincides with the first-passage-conditioned
drift obtained by Larmier, Mazzolo and
Zoia~\cite[Eq.~(21)]{LarmierMazzoloZoia2019}.
Its independence of $\mu$ is the path-level counterpart
of the factorization~\eqref{eq:drift-factorization}
of $f_\mu$, whose special case
$f_{-k}=e^{-2ak}f_k$ is referred to in the
statistical physics literature as first-passage
duality~\cite{KrapivskyRedner2018}.
Theorem~\ref{prop:reference-independent} provides an entropy-projection
formulation for the mixed absorbed and surviving path ensemble considered here.
\end{remark}

The distinction between a fixed and a freely selected survivor-speed law will
explain the reference dependence of one-observable conditioning in
Section~\ref{sec:selection}.

\section{\texorpdfstring{Local limits, escape modes and classification}{Local limits, escape modes and classification}}\label{sec:limit}

Having constructed the finite-horizon entropy
projections, we now ask what becomes of them
as the terminal horizon tends to infinity.
Does the limiting distribution of the survivor
speeds determine a unique limiting process,
and can all laws preserving the conditional
Brownian path distributions be characterized
in this way?

\subsection{The escape laws}
For $\kappa\ge0$, define
\begin{equation}\label{eq:psi}
\psi_\kappa(x)=
\begin{cases}\sinh(\kappa(a-x))/\sinh(\kappa a),&\kappa>0,\\
(a-x)/a,&\kappa=0.
\end{cases}
\end{equation}
These functions vanish at $a$, equal one at zero, and satisfy
$\tfrac12\psi_\kappa''=\tfrac12\kappa^2\psi_\kappa$.

For $\kappa>0$, let $\RR_\kappa$ be $\PP_{-\kappa}$ conditioned on $\{\tau=\infty\}$.
Writing $u_\kappa(x)=1-e^{-2\kappa(a-x)}$, its finite-time likelihood is
\[
\frac{\dd\RR_{\kappa,t}}{\dd\PP_{-\kappa,t}}
=\ind_{\{\tau>t\}}\frac{u_\kappa(X_t)}{u_\kappa(0)}.
\]
Indeed, by the Markov property, for every $A\in\mathcal F_t$,
\[
\PP_{-\kappa}(A\mid\tau=\infty)
=\frac{\EE_{-\kappa}[\ind_A\ind_{\{\tau>t\}}u_\kappa(X_t)]}{u_\kappa(0)}.
\]
On $\{\tau>t\}$, the Girsanov density relative to $\PP_0$ is
$e^{-\kappa X_t-\kappa^2t/2}$. Since
$e^{-\kappa x}u_\kappa(x)/u_\kappa(0)=\psi_\kappa(x)$,
changing the reference to $\PP_0$ gives the unified expression
\begin{equation}\label{eq:escape-density}
\frac{\dd\RR_{\kappa,t}}{\dd\PP_{0,t}}
=\ind_{\{\tau>t\}}\psi_\kappa(X_t)e^{-\kappa^2t/2}.
\end{equation}

For $\kappa=0$, ordinary conditioning on $\{\tau=\infty\}$ is unavailable,
since $\PP_0(\tau=\infty)=0$. Instead, the right-hand side of
\eqref{eq:escape-density} is the nonnegative martingale
$\ind_{\{\tau>t\}}(a-X_t)/a=(a-X_{t\wedge\tau})/a$, whose expectation
is one by optional stopping. It therefore defines a consistent Doob
transform~\cite{Doob57,Doob84}.
The distance $a-X_t$ under this transform is a three-dimensional Bessel
process started at $a$, and hence never reaches zero.
Thus \eqref{eq:escape-density} defines probability laws for every $\kappa\ge0$.
Their drifts, obtained from $\partial_x\log\psi_\kappa(x)$, are

\begin{equation}\label{eq:escape-drift}
b^{\rm esc}_\kappa(x)=
\begin{cases}-\kappa\coth(\kappa(a-x)),&\kappa>0,\\-1/(a-x),&\kappa=0.
\end{cases}
\end{equation}
Thus, under $\RR_\kappa$ with $\kappa>0$, the distance $a-X$ is the three-dimensional
Bessel process with drift $\kappa$, with generator $\tfrac12\partial_y^2+\kappa\coth(\kappa y)
\partial_y$~\cite{Williams74,RogersPitman81,BorodinSalminen}; under $\RR_0$ it is the
ordinary three-dimensional Bessel process~\cite{Pitman75,RevuzYor}. Doob transforms of this
kind, which forbid the hitting of a boundary, are also called taboo processes;
cf.~\cite{Knight69}.
Each law survives forever. Its escape speed is $\kappa$: for $\kappa>0$ this follows
from the Brownian strong law under conditioning on an event of positive probability;
for $\kappa=0$ it follows from the radial three-dimensional Brownian representation.

Given a finite measure $m$ of mass $c$, define $\QQ_m$ by \eqref{eq:intro-mixture}.
Only $p\PP_k$ contributes to absorption, and $p f_k=f_{-k}$ (the first-passage
duality of~\cite{KrapivskyRedner2018}), so
\begin{equation}\label{eq:joint-law}
\QQ_m(\tau\in\dd s)=f_\nu(s)\dd s,
\qquad \QQ_m(\tau=\infty,K\in B)=m(B).
\end{equation}

Its live-domain harmonic relative to $\PP_0$ is

\begin{equation}\label{eq:Hm}
H_m(x,t)=p e^{kx-k^2t/2}
+\int_{[0,\infty)}\psi_\kappa(x)e^{-\kappa^2t/2}m(\dd\kappa).
\end{equation}

For every such $m$, the integral is finite and smooth for $t>0$, due to Gaussian damping
in $\kappa$, and $H_{m,t}+\tfrac12H_{m,xx}=0$. Its initial normalization at $(0,0)$ is one.
The mixture is our primary path-law definition; no time-zero drift regularity is assumed
for measures $m$ without moment bounds.

Relative to $\PP_\mu$, put $h_m(x,t)=e^{-\mu x+\mu^2t/2}H_m(x,t)$.
The full stopped likelihood is
\begin{equation}\label{eq:full-density}
Z_t^m=\frac{f_\nu(\tau)}{f_\mu(\tau)}\ind_{\{\tau\le t\}}
+h_m(X_t,t)\ind_{\{\tau>t\}}.
\end{equation}
One must retain the absorption time in the first branch; $h_m(X_t,t)$ alone is not the
likelihood after stopping. Indeed, $\psi_\kappa(a)=0$ and $p=e^{-2ak}$ give
\[
h_m(a,s)=p\,e^{(k-\mu)a+(\mu^2-k^2)s/2}
=\frac{f_\nu(s)}{f_\mu(s)},\qquad s>0.
\]
This boundary identity yields the compact stopped representation
$Z_t^m=h_m(X_{t\wedge\tau},t\wedge\tau)$.

\subsection{A uniform ratio estimate}
The escape modes arise from Brownian bridges whose terminal positions recede linearly.
The following estimate includes the zero-speed boundary and allows arbitrary weakly
converging terminal measures.

\begin{lemma}\label{lem:ratio}
Fix $x<a$ and $t>0$. Let $y=a-x$, $u=T-t$, and, for $T>t$ and $v>0$, set
$R_T(v;x,t)=p_\mu(u;x,a-vT)/p_\mu(T;0,a-vT)$. Then
\begin{equation}\label{eq:ratio}
R_T(v;x,t)=e^{-\mu x+\mu^2t/2}\sqrt{T/u}
\exp\!\left(\frac{a^2}{2T}-\frac{y^2}{2u}-\frac{v^2Tt}{2u}\right)
\frac{\sinh(vTy/u)}{\sinh(av)}.
\end{equation}
After continuous extension at zero, these functions converge uniformly on $[0,\infty)$ to
\begin{equation}\label{eq:ratio-limit}
R(v;x,t)=e^{-\mu x+(\mu^2-v^2)t/2}\psi_v(x).
\end{equation}
The limit is continuous, bounded, and vanishes at infinity.
\end{lemma}
\begin{proof}
In distance coordinates the driftless kernel in the numerator is
\[
\frac2{\sqrt{2\pi u}}e^{-(v^2T^2+y^2)/(2u)}\sinh(vTy/u).
\]
Inserting the drift factors and dividing gives \eqref{eq:ratio}. At zero the extension is
\[
R_T(0;x,t)=e^{-\mu x+\mu^2t/2}(T/u)^{3/2}(y/a)
e^{a^2/(2T)-y^2/(2u)}.
\]
Writing $b_T=Ty/(T-t)$, the quotient $\sinh(b_Tv)/\sinh(av)$ extends
continuously to $v=0$ with value $b_T/a$. Since $b_T\to y$, this quotient
converges uniformly on compact $v$-intervals, including zero. The remaining
factors converge uniformly there as well.
For $T\ge2t$ and $v\ge1$, $T/u\le2$ and $Tt/u\ge t$ give the common bound
\[
0\le R_T(v;x,t)\le C\exp\{-tv^2/2+(2y-a)v\},
\]
where $C$ depends only on $x,t,a,\mu$. This tends to zero as $v\to\infty$, uniformly in $T$,
and upgrades compact convergence to uniform convergence on the entire half-line.
\end{proof}

\subsection{Convergence of the projected path laws}
\begin{theorem}\label{th:selection}
Fix $a>0$, $\mu\in\mathbb R$ and $\nu=-k<0$. For each $T$, prescribe the finite-horizon
data $(f_\nu|_{(0,T]},q_T)$ with $\int q_T=S_\nu(T)$ and finite cost \eqref{eq:finite-cost}.
Suppose that, as finite measures on $[0,\infty)$,
\begin{equation}\label{eq:weak}
q_T(v)\dd v\Rightarrow m(\dd v),\qquad m([0,\infty))=c.
\end{equation}
Then for every fixed $t<\infty$,
\[
\left\|\QQ_T^*|_{\mathcal F_t}-\QQ_m|_{\mathcal F_t}\right\|_{\TV}\longrightarrow0.
\]
The law $\QQ_m$ is given by \eqref{eq:intro-mixture}, has the joint observable law
\eqref{eq:joint-law}, and does not depend on $\mu$; by
Theorem~\ref{prop:reference-independent}, neither do the approximating projections
$\QQ_T^*$. No uniform moment bound on $q_T$, or moment condition on $m$, is
needed beyond the assumed finiteness of each projection cost.
\end{theorem}

\begin{proof}
For $t<T$, the likelihood of the restriction to $\mathcal F_t$ is the conditional
expectation of \eqref{eq:finite-density} given $\mathcal F_t$. On $\{\tau\le t\}$,
the absorbed likelihood $f_\nu(\tau)/f_\mu(\tau)$ is already
$\mathcal F_t$-measurable. On $\{\tau>t\}$, the Markov property separates
absorption in $(t,T]$ from survival until $T$, giving the likelihood $h_T(X_t,t)$, where
\begin{equation}\label{eq:hT}
h_T(x,t)=\int_t^T\frac{f_\nu(s)}{f_\mu(s)}f_\mu(s-t\mid x)\dd s
+\int_0^\infty R_T(v;x,t)q_T(v)\dd v.
\end{equation}
Here $f_\mu(\cdot\mid x)$ is the first-passage density from $x$ defined in
Section~\ref{sec:projection}.
For the survivor contribution, fix $x<a$ and $t>0$. Lemma~\ref{lem:ratio}
and weak convergence give
\[
\begin{aligned}
&\left|\int R_T(v;x,t)q_T(v)\dd v-\int R(v;x,t)m(\dd v)\right|\\
&\quad\le S_\nu(T)\sup_{v\ge0}|R_T(v;x,t)-R(v;x,t)|\\
&\qquad+\left|\int R(v;x,t)q_T(v)\dd v-\int R(v;x,t)m(\dd v)\right|
\longrightarrow0.
\end{aligned}
\]
Here all integrals are in the speed variable $v$. The first term vanishes by uniform
convergence and $S_\nu(T)\le1$; the second vanishes because $R(v;x,t)$ is bounded
and continuous and $q_T(v)\dd v\Rightarrow m(\dd v)$.
The absorption contribution in \eqref{eq:hT} increases to its integral over
$(t,\infty)$. With $r=s-t$ and $y=a-x$,
the Brownian first-passage formula yields
\begin{align*}
\int_t^\infty\frac{f_\nu(s)}{f_\mu(s)}f_\mu(s-t\mid x)\dd s
&=e^{-ak-\mu x+(\mu^2-k^2)t/2}
\int_0^\infty\frac{y}{\sqrt{2\pi r^3}}e^{-y^2/(2r)-k^2r/2}\dd r\\
&=p e^{(k-\mu)x+(\mu^2-k^2)t/2}.
\end{align*}
In the last step the integral is $e^{-ky}$, as follows by normalizing the positive-drift
first-passage density. Thus $h_T(x,t)\to h_m(x,t)$ for every $x<a,t>0$.

For fixed $t>0$, the restricted likelihoods agree on $\{\tau\le t\}$ and converge
on $\{\tau>t\}$ since $h_T(X_t,t)\to h_m(X_t,t)$. They therefore converge
$\PP_\mu$-almost surely to \eqref{eq:full-density}. Both the approximating
likelihoods and the limiting likelihood are nonnegative and integrate to one, the
latter by the probability-mixture construction of $\QQ_m$. Scheff\'e's
lemma~\cite{Scheffe1947} yields convergence in $L^1(\PP_\mu|_{\mathcal F_t})$,
and hence convergence in total variation. At $t=0$ the assertion is immediate.
The statements about the observable law were established in \eqref{eq:joint-law}.
\end{proof}

The distinction between fixed-time convergence and long-time information is important.
Local convergence alone would not identify the limiting escape speed: $K$ depends on the
entire infinite path. Here the speed law is obtained from the explicit probability mixture,
not by interchanging the two time limits.

\subsection{\texorpdfstring{Arbitrary first-passage laws and classification}{Arbitrary first-passage laws and classification}}\label{sec:classification}
The Brownian target enters the preceding results only through the absorbed likelihood
$f_\nu/f_\mu$. We now allow an arbitrary first-passage law, and show that the resulting
mixtures exhaust a natural class of path laws.

Let $g\ge0$ be a Borel function on $(0,\infty)$ with $p_g=\int_0^\infty g(s)\dd s\le1$, and
put $c_g=1-p_g$. Since $\tau<\infty$ $\PP_0$-almost surely, the formula
\begin{equation}\label{eq:Pg}
\PP^g(\dd\omega)=\frac{g}{f_0}\bigl(\tau(\omega)\bigr)\,\PP_0(\dd\omega)
\end{equation}
defines a measure of mass $p_g$ with $\PP^g(\tau\in\dd s)=g(s)\dd s$, whose conditional law
given $\tau=s$ is the first-passage bridge of the reference. When $p_g=1$, $\PP^g$ is the law
of the reference conditioned, in the sense of Baudoin~\cite{Baudoin}, to have first-passage
density $g$. By \eqref{eq:drift-factorization} and Girsanov's theorem, $\PP^{f_\nu}=p\PP_k$
when $\nu=-k<0$, and $\PP^{f_\nu}=\PP_\nu$ when $\nu>0$. For $x<a$ and $t>0$ set
\begin{equation}\label{eq:Ag}
A_g(x,t)=\int_t^\infty f_0(s-t\mid x)\,\frac{g(s)}{f_0(s)}\dd s .
\end{equation}
The ratio $f_0(s-t\mid x)/f_0(s)$ is continuous in $s\in(t,\infty)$, tends to zero as
$s\downarrow t$ and to $(a-x)/a$ as $s\to\infty$; hence $A_g(x,t)<\infty$. By the Markov
property of $\PP_0$ at time $t$,
\begin{equation}\label{eq:Pg-density}
\frac{\dd\PP^g|_{\mathcal F_t}}{\dd\PP_{0,t}}
=\frac{g}{f_0}(\tau)\ind_{\{\tau\le t\}}+A_g(X_t,t)\ind_{\{\tau>t\}} .
\end{equation}
For $g=f_\nu$ with $\nu=-k$, the absorption integral computed in the proof of
Theorem~\ref{th:selection} gives $A_{f_\nu}(x,t)=pe^{kx-k^2t/2}$.

For a finite measure $m$ on $[0,\infty)$ with $m([0,\infty))=c_g$, define
\begin{equation}\label{eq:Qgm}
\QQ_{g,m}=\PP^g+\int_{[0,\infty)}\RR_\kappa\,m(\dd\kappa),\qquad
H_{g,m}(x,t)=A_g(x,t)+\int_{[0,\infty)}\psi_\kappa(x)e^{-\kappa^2t/2}\,m(\dd\kappa).
\end{equation}
By \eqref{eq:escape-density}, \eqref{eq:Pg-density} and Tonelli's theorem, $\QQ_{g,m}$ is a
probability law and, for $t>0$,
\begin{equation}\label{eq:Qgm-density}
\frac{\dd\QQ_{g,m}|_{\mathcal F_t}}{\dd\PP_{0,t}}
=\frac{g}{f_0}(\tau)\ind_{\{\tau\le t\}}+H_{g,m}(X_t,t)\ind_{\{\tau>t\}} .
\end{equation}
As in \eqref{eq:joint-law}, $\QQ_{g,m}(\tau\in\dd s)=g(s)\dd s$ and
$\QQ_{g,m}(\tau=\infty,K\in B)=m(B)$. For $g=f_\nu$ one recovers $\QQ_{f_\nu,m}=\QQ_m$ and
$H_{f_\nu,m}=H_m$. On survival, the likelihood \eqref{eq:Qgm-density} depends only
on the current state and time; after absorption the future path is constant. Thus,
by the Markov property of the reference and the conditional change-of-measure formula,
$\QQ_{g,m}$ is Markov, as in Section~\ref{sec:family}.

Theorems~\ref{prop:reference-independent} and~\ref{th:selection}
remain valid, with the same proofs, when $f_\nu$ is replaced
by $g$, $c$ by $c_g$ and $\QQ_m$ by $\QQ_{g,m}$, provided
the finite-horizon projection costs are finite (and with
a zero survivor term when the prescribed survival mass
is zero).
In Theorem~\ref{prop:reference-independent},
$\log(f_\mu/f_0)$ is still bounded on $(0,T]$;
in Theorem~\ref{th:selection}, the absorption term in
\eqref{eq:hT} increases to
$e^{-\mu x+\mu^2t/2}A_g(x,t)$ by monotone convergence,
and the limiting likelihood still integrates to one.
Conversely, the mixtures $\QQ_{g,m}$ are the only laws
whose restrictions are absolutely continuous relative to the reference
and whose likelihoods at every finite horizon depend on
the observed data alone.
This classification, in contrast, requires no entropy
finiteness.

\begin{theorem}[Classification]\label{th:classification}
Let $\QQ$ be a probability law on the stopped path space. The following are equivalent.
\begin{enumerate}
\item[(a)] For every $T>0$, $\QQ|_{\mathcal F_T}\ll\PP_{0,T}$, and the density
$\dd\QQ|_{\mathcal F_T}/\dd\PP_{0,T}$ is a function of $Y_T$.
\item[(b)] $\QQ=\QQ_{g,m}$ for some $g$ and $m$ as above.
\end{enumerate}
In that case $g$ is the density of $\QQ(\tau\in\cdot)$ on $(0,\infty)$ and
$m(B)=\QQ(\tau=\infty,K\in B)$, so that $\QQ$ determines $m$, and $g$ up to a null set.
Moreover, $\PP_0$ may be replaced in (a) by any $\PP_\mu$, $\mu\in\mathbb R$.
\end{theorem}

\begin{proof}
If (b) holds, \eqref{eq:Qgm-density} is a function of $Y_t$, since $X_t=a-tV_t$ on
$\{\tau>t\}$; this is (a). The identification of $(g,m)$ follows from the observable law of
$\QQ_{g,m}$. The last assertion holds because $\dd\PP_{\mu,T}/\dd\PP_{0,T}$ is a positive
function of $Y_T$, as shown in the proof of Theorem~\ref{prop:reference-independent}.

Assume (a), and let $Z_t$ be the density of $\QQ|_{\mathcal F_t}$ with respect to
$\PP_{0,t}$. Consistency of the restrictions makes $(Z_t)$ a nonnegative $\PP_0$-martingale
with $\EE_0Z_t=1$. We proceed in four steps.

\emph{Step 1: the absorbed branch.} If $B\subset(0,t]$ is Lebesgue-null, then
$\PP_0(\tau\in B)=0$, hence $\QQ(\tau\in B)=\EE_0[Z_t;\tau\in B]=0$. Thus
$\QQ(\tau\in\cdot)$ has a density $g$ on $(0,\infty)$, with
$\int_0^\infty g(s)\dd s=\QQ(\tau<\infty)\le1$. On $\{\tau\le t\}$, $Z_t=\zeta_t(\tau)$ for a
Borel function $\zeta_t$, and $\int_B\zeta_tf_0\dd s=\QQ(\tau\in B)=\int_Bg\dd s$ for Borel
$B\subset(0,t]$. Hence $Z_t=(g/f_0)(\tau)$, $\PP_0$-almost surely on $\{\tau\le t\}$.

\emph{Step 2: a finite-horizon representation.} Let $0<t<T$. On $\{\tau>T\}$ write
$Z_T=\varphi_T(V_T)$, and put $q_T=\varphi_T\sigma_{0,T}$. This is the density of
$\QQ(\tau>T,V_T\in\dd v)$, so that $\int q_T(v)\dd v=\QQ(\tau>T)$. On $\{\tau>t\}$, the
martingale property, Step~1 at horizon $T$ and the Markov property of $\PP_0$ at time $t$
give, almost surely,
\[
Z_t=\int_t^T f_0(s-t\mid X_t)\,\frac{g(s)}{f_0(s)}\dd s
+\int_{-\infty}^a p_0(T-t;X_t,z)\,\varphi_T\Bigl(\frac{a-z}{T}\Bigr)\dd z .
\]
The substitution $z=a-vT$, together with $\sigma_{0,T}(v)=Tp_0(T;0,a-vT)$ and the definition
of $R_T$ in Lemma~\ref{lem:ratio} with $\mu=0$, yields $Z_t=h_T(X_t,t)$ on $\{\tau>t\}$, where
\begin{equation}\label{eq:hT-g}
h_T(x,t)=\int_t^T f_0(s-t\mid x)\,\frac{g(s)}{f_0(s)}\dd s
+\int_0^\infty R_T(v;x,t)\,q_T(v)\dd v .
\end{equation}
This is \eqref{eq:hT} with $\mu=0$ and $f_\nu$ replaced by $g$; no entropy condition is
involved.

\emph{Step 3: passage to the limit.} Regard the measures $q_T(v)\dd v$ as measures on the
compact space $[0,\infty]$; their masses are at most one. By Helly's selection theorem there
exist $T_j\to\infty$ and a finite measure $\bar m$ on $[0,\infty]$ such that
$q_{T_j}(v)\dd v\Rightarrow\bar m$ on $[0,\infty]$. Fix $x<a$ and $t>0$. Each function
$R_T(\cdot\,;x,t)$ vanishes at infinity, and so does the limit $R(\cdot\,;x,t)$ of
Lemma~\ref{lem:ratio}. Extended by zero at $v=\infty$, these functions are continuous on
$[0,\infty]$, and the uniform convergence of Lemma~\ref{lem:ratio} holds on $[0,\infty]$.
Therefore, with $m$ the restriction of $\bar m$ to $[0,\infty)$,
\[
\int_0^\infty R_{T_j}(v;x,t)\,q_{T_j}(v)\dd v\longrightarrow
\int_{[0,\infty]}R(v;x,t)\,\bar m(\dd v)
=\int_{[0,\infty)}\psi_v(x)e^{-v^2t/2}\,m(\dd v).
\]
Mass of $\bar m$ at infinite speed does not contribute, because $R(\infty;x,t)=0$. The first
term of \eqref{eq:hT-g} increases to $A_g(x,t)$. Hence $h_{T_j}(x,t)\to H_{g,m}(x,t)$ for all
$x<a$ and $t>0$, where $H_{g,m}$ is given by \eqref{eq:Qgm} with this $m$. Since
$Z_t=h_{T_j}(X_t,t)$ on $\{\tau>t\}$ for every $j$, we obtain $Z_t=H_{g,m}(X_t,t)$ almost
surely on $\{\tau>t\}$, for every $t>0$.

\emph{Step 4: no loss of mass.} Let $\QQ'=\PP^g+\int_{[0,\infty)}\RR_\kappa\,m(\dd\kappa)$, a
finite measure of mass $p_g+m([0,\infty))$. Its density on $\mathcal F_t$ is again given by
\eqref{eq:Qgm-density}. By Steps~1 and~3, $\QQ$ and $\QQ'$ coincide on $\mathcal F_t$ for
every $t>0$. In particular $p_g+m([0,\infty))=\QQ(\Omega)=1$, so $m([0,\infty))=c_g$. Since
also $\bar m([0,\infty])=\lim_j\QQ(\tau>T_j)=c_g$, we have $\bar m(\{\infty\})=0$: no mass of
the survivor speed laws escapes to infinity. Thus $\QQ'=\QQ_{g,m}$, and $\QQ=\QQ_{g,m}$ on the
algebra $\bigcup_t\mathcal F_t$, which generates $\mathcal F_\infty$.
\end{proof}

\begin{corollary}\label{cor:classification}
Let $g$ be as above, and consider the laws satisfying (a) of
Theorem~\ref{th:classification} with first-passage density $g$.
\begin{enumerate}
\item[(i)] If $p_g=1$, the only such law is $\PP^g$.
\item[(ii)] If $p_g<1$, they are exactly the laws $\QQ_{g,m}$ with $m([0,\infty))=c_g$, and
they are parameterized by the escape-speed law $m/c_g$ of the surviving paths.
\item[(iii)] For $g=f_\nu$ with $\nu=-k<0$, they are the laws $\QQ_m$ of
\eqref{eq:intro-mixture}, and they are exactly the local limits obtained in
Theorem~\ref{th:selection}.
\end{enumerate}
\end{corollary}
\begin{proof}
Items (i) and (ii) restate Theorem~\ref{th:classification}. For (iii),
Theorem~\ref{th:selection} shows that its limits have the form $\QQ_m$. Conversely, given
$m$, choose densities $q_T$ of mass $S_\nu(T)$, bounded and supported in compact subsets of
$(0,\infty)$, with $q_T(v)\dd v\Rightarrow m$. Their costs \eqref{eq:finite-cost} are finite,
and Theorem~\ref{th:selection} yields $\QQ_m$ as the corresponding limit.
\end{proof}

\begin{remark}[Interpretation]\label{rem:classification}
Condition (a) states that, at every horizon, $\QQ$ keeps the conditional laws of the
reference given $Y_T$: first-passage bridges on $\{\tau\le T\}$, and Brownian bridges
conditioned to stay below $a$ on $\{\tau>T\}$. At each horizon where the relative entropy is finite, this condition is equivalent to saying that $\QQ|_{\mathcal F_T}$ is the entropy projection of $\PP_{0,T}$ onto its own observable
law (Proposition~\ref{prop:projection}). Theorem~\ref{th:classification} is thus an analogue,
for the absorbed process and the observable $Y_T$, of the description of diffusions sharing
the bridges of a given process~\cite{BenjaminiLee,Fitzsimmons}. The Markov property is not
assumed, but obtained. The laws of class (a) are in one-to-one correspondence with the laws
of $Y$ whose restriction to finite hitting times is absolutely continuous.
Conditioning on a prescribed, possibly defective, first-passage law was studied
in~\cite{MonthusMazzolo,Mazzolo,FrancoisElieMazzolo}. Corollary~\ref{cor:classification}
shows that, within class (a), the first-passage law determines the process if and only if it
is not defective; otherwise, the remaining freedom is exactly the escape-speed law of the
survivors. Condition~(a) need only be checked along a sequence
$T_n\to\infty$: for any $t>0$, choosing $T_n>t$
gives absolute continuity on $\mathcal F_t$, and
the conditional-expectation argument of Step~2
shows that the corresponding likelihood is a
function of $Y_t$.

The case $g=0$ has an analytic content. Let $G\ge0$ be such that
$Z_t=G(X_t,t)\ind_{\{\tau>t\}}$, $t>0$, is a $\PP_0$-martingale with expectation one. Steps
1--4 of the proof use only the martingale $(Z_t)$; here $g=0$, and they give
$G(x,t)=\int_{[0,\infty)}\psi_\kappa(x)e^{-\kappa^2t/2}\,m(\dd\kappa)$ for every $t>0$ and
almost every $x<a$ (every $x<a$ if $G$ is continuous), with $m$ a probability measure: every nonnegative space--time harmonic function $G$ for which
$\ind_{\{\tau>t\}}G(X_t,t)$ is a normalized true $\PP_0$-martingale at all finite times
admits a mixture representation in terms of escape harmonics. The true-martingale requirement is essential: the first-passage kernels
$f_0(s-t\mid x)\ind_{\{t<s\}}$ solve the backward heat equation away from
the boundary point $(a,s)$ and vanish at $x=a$ for $t<s$, but their
associated likelihood loses mass at time $s$. 
This is the half-line counterpart of the classical
representation of nonnegative solutions of
$h_t+\tfrac12h_{xx}=0$ on $\mathbb R\times(0,\infty)$
as mixtures of the exponentials $e^{\xi x-\xi^2t/2}$.
This representation follows from Widder's work on
nonnegative temperatures and the Appell
transformation~\cite{Widder44,Widder63}
(see also~\cite{Doob84}).
We refer to~\cite{Widder53} for the semi-infinite rod
and to~\cite{Franceschi25} for recent work on parabolic
Martin boundaries of killed space--time Brownian motion. Whether positive space--time harmonic
functions are mixtures of functions of product form depends on the
domain~\cite{BurdzySalisbury}; on the half-line, the proof of Theorem~\ref{th:classification}
obtains this representation directly from Lemma~\ref{lem:ratio}.
\end{remark}

\begin{remark}[Other references with Brownian bridges]\label{rem:riccati}
The proof of Theorem~\ref{prop:reference-independent} uses only that the likelihood of the
reference with respect to $\PP_{0,T}$ is a positive function of $Y_T$. For the law $\PP^b$ of a nonexplosive diffusion
$\mathrm dX_t=b(X_t)\dd t+\mathrm dW_t$, $X_0=0$, stopped at $\tau$, with
$b\in C^1((-\infty,a])$ and $B'=b$, localized Girsanov's theorem and It\^o's formula give
\[
\frac{\dd\PP^b_T}{\dd\PP_{0,T}}
=\exp\Bigl\{B(X_T)-B(0)-\tfrac12\int_0^{T\wedge\tau}(b'+b^2)(X_s)\dd s\Bigr\},
\]
a function of $Y_T$ when $b'+b^2\equiv\lambda$ is constant, the condition of Benjamini and
Lee~\cite{BenjaminiLee}. With $b=\varphi'/\varphi$, $\varphi''=\lambda\varphi$ and $\varphi>0$
on $(-\infty,a]$, the likelihood is $\varphi(X_T)e^{-\lambda(T\wedge\tau)/2}/\varphi(0)$, a true martingale on every finite horizon for the families listed below:
their drifts are bounded on $(-\infty,a]$, so the stopped Girsanov exponential
satisfies Novikov's criterion. The admissible drifts
are the constants, the tanh drift $\kappa\tanh(\kappa x+\theta)$ of~\cite{FrancoisElieMazzolo},
and, owing to the barrier, $-\kappa\coth(\kappa(\ell-x))$ and the taboo drift $-1/(\ell-x)$ with
$\ell>a$ (for the latter, see~\cite[Sect.~V]{FrancoisElieMazzolo}). By Proposition~\ref{prop:homogeneous-class},
these references and the escape laws $\RR_\kappa$,
which correspond to the limiting case $\ell=a$,
are the only time-homogeneous laws of class~(a).
Equivalently, they are exactly the mixtures
$w\PP_\kappa+(1-w)\RR_\kappa$,
with $\kappa\ge0$ and $w\in[0,1]$.
For all the nonsingular reference laws in the preceding list, the log-likelihood
relative to $\PP_{0,T}$ grows at most linearly in $v$ on the surviving branch
and is bounded on the absorbed branch. The survivor density therefore retains Gaussian
exponential integrability in $v^2$. The entropy-inequality argument of
Theorem~\ref{prop:reference-independent} gives the same finite-cost equivalence,
and Theorems~\ref{prop:reference-independent} and~\ref{th:selection} hold for
these references with the same projections and limits as for Brownian references.
Pure escape references are not equivalent to $\PP_{0,T}$ and are treated separately in
Remark~\ref{rem:fp-conditioning}.

This reciprocal-characteristic description complements the time-homogeneous
classification in Proposition~\ref{prop:homogeneous-class}.
\end{remark}

\section{Markovian structure of the limiting family}\label{sec:family}

The limiting laws have been identified as mixtures
of absorbed and escaping path laws.
What stochastic dynamics do these mixtures generate?
In particular, are they Markovian, and under
what conditions are their drifts time-homogeneous?

\subsection{The conditioned dynamics}

Although arbitrary mixtures of Markov laws need not be Markov, \eqref{eq:intro-mixture}
has this property. On survival to $t$, the posterior weight of each component is a function
of $(X_t,t)$, as follows from its likelihood relative to $\PP_0$; after absorption the path
is constant. Equivalently, the live transition kernel is
\[
p_0(s-t;x,z)\frac{H_m(z,s)}{H_m(x,t)}\dd z,\qquad s>t,
\]
with the remaining mass assigned to absorption. More precisely, conditional on
survival at $(x,t)$, the absorption-time density at $s>t$ is
$f_0(s-t\mid x)H_m(a,s)/H_m(x,t)$. Both the surviving and absorbed
contributions depend on the past only through the current state and time,
which proves the Markov property. For a smooth compactly supported test
function $f$ in $(-\infty,a)$, the interior generator is
\[
\frac{1}{H_m}\left[\partial_t(H_m f)+\tfrac12\partial_{xx}(H_m f)\right]
=\tfrac12 f''+\partial_x\log H_m\,f'.
\]
Thus the drift is $b_m=\partial_x\log H_m$ for $t>0$; the zero-order term vanishes by
the backward heat equation. The process is stopped at its first hit of $a$.
The density process relative to $\PP_0$ is
$Z_t=H_m(X_{t\wedge\tau},t\wedge\tau)$, by
\eqref{eq:full-density} with $\mu=0$.
On an underlying Brownian realization, it is a martingale
starting from one and admits a continuous version with
$\dd Z_t=\theta_t\dd W_t$, by the Brownian martingale
representation theorem. This version is strictly positive:
it dominates the continuous positive density of $p\PP_k$
(first at rational times, then by continuity).
Thus its stochastic logarithm has locally finite quadratic
variation, $\int_0^t(\theta_s/Z_s)^2\dd s<\infty$ almost surely.
For positive times before absorption, It\^o's formula and the
backward heat equation identify $\theta_s/Z_s=b_m(X_s,s)$;
after absorption the density is constant. By localization
away from time zero and then taking the initial time down to
zero, we obtain
\[
\int_0^{t\wedge\tau}b_m(X_s,s)^2\dd s<\infty
\]
almost surely at every finite horizon (also under $\QQ_m$
by local absolute continuity).
Girsanov's theorem therefore shows that, under
$\QQ_m$, $X$ solves
\[
\mathrm dX_t=b_m(X_t,t)\dd t+\mathrm d\widetilde W_t,
\qquad t<\tau,
\]
with $\widetilde W$ a Brownian motion (on an
extension if necessary). No regularity or
integrability assumption on the drift near
$t=0$ is needed a priori.

\begin{remark}[Markovian projection of the mixture $\QQ_m$]
\label{rem:markovian-projection}
The drift $b_m=\partial_x\log H_m$ also admits
an interpretation in terms of the Markovian projection
of Gy\"ongy and Brunick--Shreve
\cite{Gyongy86,BrunickShreve13}.
Enlarge the probability space by a label $L$ with values in
$\{\mathrm B\}\cup[0,\infty)$ and law $p\,\delta_{\mathrm B}+m$, a probability
measure since $m([0,\infty))=c=1-p$. Given $L=\mathrm B$, let the stopped path
have law $\PP_k$, and given $L=\kappa$, let it have law $\RR_\kappa$; the path
then has law $\QQ_m$, and $L$ records which component in
\eqref{eq:intro-mixture} has been drawn.
Suppose that this label is revealed at time zero, that is, work in the
filtration $\mathcal G_t=\mathcal F_t\vee\sigma(L)$. Before absorption the drift
is then $\beta_t=k$ if $L=\mathrm B$, and $\beta_t=b_\kappa^{\rm esc}(X_t)$ if
$L=\kappa$, as in \eqref{eq:escape-drift}.

What changes if only the stopped path is observed?
On $\{\tau>t\}$, Bayes' formula, the Girsanov density $e^{kX_t-k^2t/2}$ of
$\PP_k$ and \eqref{eq:escape-density} give the
posterior weights of the Brownian component and the escape components,
respectively, conditional on $\mathcal F_t$. Writing $x=X_t$, these are
\[
\frac{p e^{kx-k^2t/2}}{H_m(x,t)}
\qquad\text{and}\qquad
\frac{\psi_\kappa(x)e^{-\kappa^2t/2}}{H_m(x,t)}\,m(\dd\kappa),
\]
that is, the two contributions to $H_m(x,t)$ in \eqref{eq:Hm}, normalized
by their sum.
Since these weights depend on the observed path only through $X_t$ at
fixed $t$, the tower property shows that the filtering projection
$\EE_{\QQ_m}[\beta_t\mid\mathcal F_t]$ and the Markovian projection
$\EE_{\QQ_m}[\beta_t\mid X_t]$ coincide on $\{\tau>t\}$; for $x<a$, the event
$\{X_t=x\}$ is contained in $\{\tau>t\}$.
Using $b_\kappa^{\rm esc}\psi_\kappa=\psi_\kappa'$, we obtain
\[
\begin{aligned}
\bar b_m(x,t)
&=
\frac{
kp e^{kx-k^2t/2}
+\displaystyle\int_{[0,\infty)}
\psi_\kappa'(x)e^{-\kappa^2t/2}\,m(\dd\kappa)
}{
H_m(x,t)
}\\
&=\partial_x\log H_m(x,t)=b_m(x,t).
\end{aligned}
\]
The differentiation under the integral is justified
for $t>0$ by the Gaussian damping in $\kappa$.
The instantaneous variance is one before absorption, and both
coefficients vanish after absorption.

The identity $\bar b_m=b_m$ agrees with the Girsanov representation
obtained above in the filtration $(\mathcal F_t)$. When the labelled drift is
integrable on finite time intervals, for instance when
$\int\kappa\,m(\dd\kappa)<\infty$, it is also an instance of the innovation
theorem of filtering theory~\cite{LiptserShiryaev}: the process
$X_{t\wedge\tau}-\int_0^{t\wedge\tau}\EE_{\QQ_m}[\beta_s\mid\mathcal F_s]\dd s$
is then an $(\mathcal F_t)$-Brownian motion stopped at $\tau$. Indeed,
$\kappa\coth(\kappa d)\le\kappa+1/d$, and under $\RR_\kappa$ the distance
$D=a-X$ dominates, by comparison of drifts, a three-dimensional Bessel process
started at $a$, so that $\EE_{\RR_\kappa}[D_s^{-1}]\le a^{-1}$.
This calculation uses the projection formula pointwise on the live
domain, without invoking a mimicking theorem for measures $m$ with
no moment bounds; the Girsanov argument above requires no such
integrability. In general, matching one-time marginals does not
identify a path law. Here the common Doob-transform structure already
gives the transition kernel above, so the mixture itself realizes
the projected dynamics.
\end{remark}

The posterior weights in Remark~\ref{rem:markovian-projection} give
a direct interpretation of the type-I and type-II drifts in
\eqref{eq:intro-typeI} and \eqref{eq:intro-typeII}.
When $m=c\delta_\kappa$, only two possibilities remain for a path
still alive at time $t$. It will either hit $a$ later or survive
forever with speed $\kappa$. The posterior probability of the latter
event is
\begin{equation}\label{eq:posterior}
w_\kappa(x,t)=\frac{c\psi_\kappa(x)e^{-\kappa^2t/2}}
{p e^{kx-k^2t/2}+c\psi_\kappa(x)e^{-\kappa^2t/2}}.
\end{equation}
Writing $b_\kappa(x,t):=b_{c\delta_\kappa}(x,t)$ for the mixture drift, we thus obtain
\begin{equation}\label{eq:single-drift}
b_\kappa(x,t)=k(1-w_\kappa(x,t))
-w_\kappa(x,t)\kappa\coth(\kappa(a-x)),
\end{equation}
with $\kappa\coth(\kappa(a-x))$ interpreted as $1/(a-x)$ at zero.
This formula separates the positive drift of paths destined for absorption from the
repulsion and escape of paths destined to survive.

For $\kappa=0$, the harmonic $H_{c\delta_0}$ in \eqref{eq:Hm} reduces to
$p e^{kx-k^2t/2}+c(a-x)/a$. Its logarithmic derivative is precisely the type-I drift
of \cite[Eq.~(3.5)]{Mazzolo}, with target parameter $\lambda=-k$.
When $\kappa>0$, write the corresponding reference drift as $\mu=-\kappa$. Relative to
that reference, the harmonic is $h_{c\delta_\kappa}(x,t)=e^{\kappa x+\kappa^2t/2}H_{c\delta_\kappa}(x,t)$, so
\[
h_{c\delta_\kappa}(x,t)=p e^{(k+\kappa)x+(\kappa^2-k^2)t/2}
+c\frac{1-e^{-2\kappa(a-x)}}{1-e^{-2\kappa a}},
\]
which is the harmonic in \cite[Eq.~(3.7)]{Mazzolo} and produces its type-II diffusion
\cite[Eq.~(3.9)]{Mazzolo}. Finally, for $\kappa=k$,
\begin{equation}\label{eq:canonical-identity}
p e^{kx}+c\frac{\sinh(k(a-x))}{\sinh(ka)}=e^{-kx},
\end{equation}
so $H_m(x,t)=e^{-kx-k^2t/2}$ and the drift is the canonical value $\nu=-k$.

Every positive single speed therefore recovers a member of the known type-II family,
possibly the canonical member. The extension supplied by general $m$ is the coexistence
of several, or continuously distributed, escape speeds. If $m$ has at least two support
points, its law cannot coincide with any of these single-speed processes, since their
survivor speed laws differ.

\subsection{\texorpdfstring{Time-homogeneous members of the classified family}{Time-homogeneous members of the classified family}}

The interior drift of a law of class~(a) of Theorem~\ref{th:classification} generally
depends on time. The time-homogeneous members of the class can be listed: they are the
references of Remark~\ref{rem:riccati} and the escape laws.

\begin{proposition}\label{prop:homogeneous-class}
Let $\QQ=\QQ_{g,m}$ be a law of class~(a) such that
$\QQ(\tau>t)>0$ for every $t>0$; equivalently,
$H_{g,m}>0$ on $(-\infty,a)\times(0,\infty)$.
This fails precisely when $m=0$ and $g$ vanishes almost
everywhere on some half-line $(t_0,\infty)$.
The following are equivalent.

\begin{enumerate}

\item[(i)] The interior drift
$\partial_x\log H_{g,m}(x,t)$ does not depend on $t$.

\item[(ii)] $H_{g,m}(x,t)=e^{-\lambda t/2}r(x)$
for some $\lambda\ge0$ and some solution $r$
of $r''=\lambda r$ with $r>0$ on $(-\infty,a)$
and $r(0)=1$.

\item[(iii)] $\QQ$ is the law of the solution of
$\mathrm dX_t=b(X_t)\dd t+\mathrm dW_t$,
$X_0=0$, stopped at $a$, where $b$ is a constant,
or $b(x)=\kappa\tanh(\kappa x+\theta)$,
or $b(x)=-\kappa\coth(\kappa(\ell-x))$,
or $b(x)=-1/(\ell-x)$, with $\kappa>0$,
$\theta\in\mathbb R$ and $\ell\ge a$.
For the last two drift families, the case $\ell=a$
corresponds to a singular drift at the boundary.
The SDE nevertheless admits a unique global strong
solution, which almost surely never reaches $a$.

\item[(iv)] $\QQ=w\,\PP_\kappa+(1-w)\,\RR_\kappa$
for some $\kappa\ge0$ and $w\in[0,1]$.

\end{enumerate}

In that case $b=r'/r$,
$g(s)=r(a)e^{-\lambda s/2}f_0(s)$
for almost every $s>0$, and
$m=c_g\delta_{\sqrt\lambda}$.

In terms of (iv), $\kappa=\sqrt\lambda$, $w=p_g$,
\[
r(x)=w\,e^{\kappa x}+(1-w)\psi_\kappa(x),
\]
and $g=w\,f_\kappa$ almost everywhere.

Every law listed in (iii) belongs to class~(a).
The cases $\ell=a$ in the last two drift families
correspond to the escape laws $\RR_\kappa$ and $\RR_0$;
all other cases are the references of
Remark~\ref{rem:riccati}.

\end{proposition}
\begin{proof}
We first note that $H_{g,m}$ is smooth and satisfies
$\partial_tH_{g,m}+\tfrac12\partial_{xx}H_{g,m}=0$ on $(-\infty,a)\times(0,\infty)$. For the
escape part this was observed after \eqref{eq:Hm}. For $A_g$, the kernel
$(x,t)\mapsto f_0(s-t\mid x)\ind_{\{t<s\}}$ is smooth on $\{x<a\}$ and solves the backward
heat equation there; its derivatives of any order, divided by $f_0(s)$, are bounded
uniformly in $s>t$ when $(x,t)$ ranges over a compact subset of
$(-\infty,a)\times(0,\infty)$. Since $g$ is integrable, one may differentiate under the
integral sign in \eqref{eq:Ag}.

\emph{(i) implies (ii).} If $\partial_x\log H_{g,m}=b(x)$, then $H_{g,m}(x,t)=A(t)r(x)$ with
$A(t)=H_{g,m}(0,t)>0$ and $r(x)=\exp\int_0^xb(z)\dd z>0$, so that $r(0)=1$. The heat equation
gives $A'(t)/A(t)=-r''(x)/(2r(x))$; both sides are therefore equal to a constant
$-\lambda/2$, that is, $A(t)=A_0e^{-\lambda t/2}$ and $r''=\lambda r$ on $(-\infty,a)$. If
$\lambda$ were negative, $r$ would be a sinusoid with zeros in $(-\infty,a)$; hence
$\lambda\ge0$. It remains to prove that $A_0=1$. The function $r$ extends to a solution on
$\mathbb R$, with $r(a)\ge0$ and $|r(x)|\le C(1+|x|)e^{\sqrt\lambda|x|}$. By It\^o's formula,
$M_t=e^{-\lambda(t\wedge\tau)/2}r(X_{t\wedge\tau})$ is a nonnegative local martingale under
$\PP_0$. It is a true martingale, because
$\sup_{s\le t}M_s\le C(1+\sup_{s\le t}|X_s|)\exp(\sqrt\lambda\sup_{s\le t}|X_s|)$ is integrable, including when $\lambda=0$, and
$\EE_0M_t=r(0)=1$. By \eqref{eq:Qgm-density}, the density $Z_t$ of $\QQ|_{\mathcal F_t}$
relative to $\PP_{0,t}$ satisfies
\[
Z_t-A_0M_t=\Phi(\tau)\ind_{\{\tau\le t\}},\qquad
\Phi(s)=\frac{g(s)}{f_0(s)}-A_0r(a)e^{-\lambda s/2}.
\]
Taking expectations under $\PP_0$ and using
$\EE_0 Z_t=\EE_0 M_t=1$, we obtain
\[
1-A_0
=\EE_0\bigl[\Phi(\tau)\ind_{\{\tau\le t\}}\bigr]
=\int_0^t\Phi(s)f_0(s)\dd s,
\qquad t>0,
\]
where the last equality follows from the fact that
$\tau$ has density $f_0$ under $\PP_0$.
Since
\[
\Phi(s)f_0(s)
=g(s)-A_0r(a)e^{-\lambda s/2}f_0(s)
\]
is integrable on $(0,\infty)$, letting $t\downarrow0$
yields $A_0=1$.
Consequently,
\[
\int_0^t\Phi(s)f_0(s)\dd s=0
\qquad\text{for every }t>0.
\]
By absolute continuity of the indefinite integral,
$\Phi(s)f_0(s)=0$ almost everywhere, and since
$f_0(s)>0$ for every $s>0$, we conclude that
$\Phi=0$ almost everywhere. This proves (ii),
together with
\begin{equation}\label{eq:homogeneous-density}
g(s)=r(a)e^{-\lambda s/2}f_0(s)\quad\text{for almost every }s,\qquad
Z_t=e^{-\lambda(t\wedge\tau)/2}r(X_{t\wedge\tau}).
\end{equation}

\emph{(ii) implies (iii).} The argument just given, with $A_0=1$, shows that
\eqref{eq:homogeneous-density} holds. The admissible functions $r$ are listed as follows. If
$\lambda=0$, $r$ is affine and positive on $(-\infty,a)$: either $r=1$, or $r(x)=(\ell-x)/\ell$
with $\ell\ge a$. If $\lambda=\kappa^2>0$, then $r(x)=\alpha e^{\kappa x}+\beta e^{-\kappa x}$
with $\alpha+\beta=1$, and positivity as $x\to-\infty$ forces $\beta\ge0$. The cases $\beta=0$
and $\alpha=0$ give $r(x)=e^{\pm\kappa x}$; the case $\alpha,\beta>0$ gives
$r(x)=\cosh(\kappa x+\theta)/\cosh\theta$; and the case $\alpha<0<\beta$ gives
$r(x)=\sinh(\kappa(\ell-x))/\sinh(\kappa\ell)$, whose zero $\ell>0$ must satisfy $\ell\ge a$. The
corresponding drifts $b=r'/r$ are those of (iii). If $r(a)>0$, then $b$ is smooth and
bounded on $(-\infty,a]$, and $Z_t$ in \eqref{eq:homogeneous-density} is the likelihood of
$\PP^b$ displayed in Remark~\ref{rem:riccati}, with $\varphi=r$; hence $\QQ=\PP^b$. If
$r(a)=0$, then $\ell=a$ and $r=\psi_{\sqrt\lambda}$, so that $Z_t$ is the likelihood
\eqref{eq:escape-density} and $\QQ=\RR_{\sqrt\lambda}$, with drift \eqref{eq:escape-drift}.
In this singular case the escape law supplies a global weak solution which never reaches
$a$. The drift is locally Lipschitz on $(-\infty,a)$, so localization gives pathwise
uniqueness. Weak existence and pathwise uniqueness then give, by the Yamada--Watanabe
theorem~\cite{RevuzYor}, a unique global strong solution, which almost surely never reaches $a$.

\emph{(iii) implies (i).}
Define
\[
r(x)=\exp\left(\int_0^x b(z)\dd z\right).
\]
For each of the drift families listed in (iii),
$b'+b^2\equiv\lambda$ is a nonnegative constant.
Hence $r''=\lambda r$, with $r(0)=1$ and
$r>0$ on $(-\infty,a)$.

When $r(a)>0$, the likelihood is given by
Remark~\ref{rem:riccati}.
When $r(a)=0$, which corresponds to $\ell=a$
in the last two drift families, uniqueness in law
identifies the solution with the Doob transform
$\RR_{\sqrt\lambda}$, whose drift is given by
\eqref{eq:escape-drift}.
Its likelihood is therefore given by
\eqref{eq:escape-density}, with
$r=\psi_{\sqrt\lambda}$.

Thus, in both cases, the likelihood relative to
$\PP_{0,t}$ is
\[
Z_t=e^{-\lambda(t\wedge\tau)/2}
    r(X_{t\wedge\tau}).
\]
Equivalently,
\[
Z_t=
\begin{cases}
r(a)e^{-\lambda\tau/2},&\tau\le t,\\[1mm]
e^{-\lambda t/2}r(a-tV_t),&\tau>t.
\end{cases}
\]
Since $V_t=(a-X_t)/t$, this likelihood is a
function of $Y_t$ alone. The law therefore
belongs to class~(a) of
Theorem~\ref{th:classification}.

Comparing the surviving branch of this
likelihood with \eqref{eq:Qgm-density} gives
\[
H_{g,m}(X_t,t)=e^{-\lambda t/2}r(X_t)
\qquad\text{on }\{\tau>t\},
\]
$\PP_0$-almost surely.
By the strict positivity of the killed
Brownian transition density and the
continuity of both sides, we obtain
\[
H_{g,m}(x,t)=e^{-\lambda t/2}r(x)
\qquad (x<a,\ t>0).
\]
Consequently,
\[
\partial_x\log H_{g,m}(x,t)
=\frac{r'(x)}{r(x)},
\]
which is independent of time. This proves (i).

\emph{(ii) implies (iv).} Assume (ii). Then \eqref{eq:homogeneous-density} and the Laplace transform
$\int_0^\infty f_0(u\mid x)e^{-\lambda u/2}\dd u=e^{-\sqrt\lambda(a-x)}$ give
\[
A_g(x,t)=r(a)e^{-\lambda t/2}e^{-\sqrt\lambda(a-x)},\qquad
p_g=r(a)e^{-\sqrt\lambda a}.
\]
Thus $r(x)-r(a)e^{-\sqrt\lambda(a-x)}$ solves $r''=\lambda r$, vanishes at $a$ and equals
$c_g$ at zero: it is $c_g\psi_{\sqrt\lambda}$. Hence
$H_{g,m}=H_{g,c_g\delta_{\sqrt\lambda}}$, and $m=c_g\delta_{\sqrt\lambda}$ by the
uniqueness in Theorem~\ref{th:classification}.
Writing $\kappa=\sqrt\lambda$ and $w=p_g$,
the factorization~\eqref{eq:drift-factorization} gives
\[
g(s)=r(a)e^{-\kappa a}f_\kappa(s)
=w f_\kappa(s)
\]
for almost every $s>0$.
Consequently, $\PP^g=w\PP_\kappa$ and
$m=(1-w)\delta_\kappa$.
The mixture representation of
Theorem~\ref{th:classification} therefore yields
\[
\QQ=w\PP_\kappa+(1-w)\RR_\kappa,
\]
with
\[
r(x)=w\,e^{\kappa x}+(1-w)\psi_\kappa(x).
\]
This proves (iv).

\emph{(iv) implies (ii).}
By the likelihood formulas for $\PP_\kappa$ and
$\RR_\kappa$, the mixture belongs to class~(a),
and its likelihood on $\{\tau>t\}$ is given by
\[
H_{g,m}(x,t)=e^{-\kappa^2t/2}
\left[w\,e^{\kappa x}+(1-w)\psi_\kappa(x)\right].
\]
The function in brackets is strictly positive on
$(-\infty,a)$, equals one at zero, and satisfies
$r''=\kappa^2r$, since both $e^{\kappa x}$ and
$\psi_\kappa(x)$ satisfy this equation.
This proves (ii) with $\lambda=\kappa^2$.

Finally, the likelihood representation established
in the proof of (iii) $\Rightarrow$ (i) also shows that
every law listed in (iii) belongs to class~(a).
\end{proof}

For the Brownian first-passage target, the canonical law
is the only time-homogeneous member of the classified family.

\begin{proposition}\label{prop:homogeneous}
Within the family $\{\QQ_m:m([0,\infty))=c\}$, the canonical Brownian law $\PP_\nu$ is
the only member with a time-independent interior drift.
\end{proposition}
\begin{proof}

Here $g=f_\nu$, and $H_m=H_{f_\nu,m}>0$ since $p>0$. Suppose that the drift of $\QQ_m$ does
not depend on time. By \eqref{eq:drift-factorization}, $f_\nu(s)=e^{-ka-k^2s/2}f_0(s)$, so
Proposition~\ref{prop:homogeneous-class} gives $\lambda=k^2$ and $r(a)=e^{-ka}$. Thus
$r(x)=\alpha e^{kx}+\beta e^{-kx}$ with $\alpha+\beta=1$ and
$\alpha e^{ka}+\beta e^{-ka}=e^{-ka}$, that is, $\alpha(e^{ka}-e^{-ka})=0$. Hence
$\alpha=0$, $r(x)=e^{-kx}$ and the drift is $-k$: $\QQ_m=\PP_\nu$.
Alternatively, under the time-homogeneity assumption,
Proposition~\ref{prop:homogeneous-class}(iv) gives $\QQ_m=w\PP_\kappa+(1-w)\RR_\kappa$
with $w=p_{f_\nu}=p$, so that $p\,f_\kappa=f_\nu=p\,f_k$ almost everywhere.
Since
\[
\frac{f_\kappa(s)}{f_k(s)}
=e^{(\kappa-k)a-(\kappa^2-k^2)s/2}
\]
by~\eqref{eq:drift-factorization}, this forces
$\kappa=k$.
Consequently, $m=c\delta_k$ and
$\QQ_m=p\PP_k+c\RR_k=\PP_\nu$,
by~\eqref{eq:canonical-identity}.
Conversely,
\eqref{eq:canonical-identity} shows that $H_{c\delta_k}(x,t)=e^{-kx-k^2t/2}$, so that
$\PP_\nu=\QQ_{c\delta_k}$ has the constant drift $\nu$.

\end{proof}

More generally, Proposition~\ref{prop:homogeneous-class}(iv)
shows that a nonzero first-passage density $g$ admits a
time-homogeneous law of class~(a) if and only if
$g=w\,f_\kappa$ almost everywhere for some $\kappa\ge0$
and $w\in(0,1]$.
Such a law is necessarily unique, since the factorization
\[
\frac{g(s)}{f_0(s)}
=w\,e^{\kappa a-\kappa^2s/2}
\]
determines both $\kappa$ and $w$.
In contrast, for $g=0$ almost everywhere, the time-homogeneous laws of
class~(a) are exactly the escape laws $\RR_\kappa$,
$\kappa\ge0$.

\subsection{\texorpdfstring{The apparent reversal of drift}{The apparent reversal of drift}}

The mixture interpretation also resolves an apparent paradox in the type-II drift
(compare~\cite[Eq.~(3.10)]{Mazzolo}).
If $\kappa>k$, then in \eqref{eq:single-drift} at any fixed interior position $x$ the escape term decays faster
than the absorbed term, and $b_\kappa(x,t)\to k>0$ as $t\to\infty$. Nevertheless
the surviving paths satisfy $X_t/t\to-\kappa$. A fixed spatial point at a large time
samples a different population: paths remaining there are increasingly likely to be
absorbed late. The limit is taken at fixed $x$, not along a surviving trajectory.
Indeed, along an $\RR_\kappa$-typical path, $X_t/t\to-\kappa$;
since $\psi_\kappa(x)\sim e^{\kappa(a-x)}/(2\sinh(\kappa a))$ as $x\to-\infty$,
\eqref{eq:posterior} gives $w_\kappa(X_t,t)\to1$, and hence
$b_\kappa(X_t,t)\to-\kappa$. The positive fixed-position drift is therefore
compatible with ballistic escape on the surviving component.
If instead $0\le\kappa<k$, the escape term dominates at fixed $x$, and $b_\kappa(x,t)$
tends to the escape drift $-\kappa\coth(\kappa(a-x))$ of $\RR_\kappa$ (to $-1/(a-x)$ if
$\kappa=0$), not to $-\kappa$; no reversal of sign occurs.

\section{Entropy growth and terminal precision}\label{sec:cost}

Now that the limiting path laws have been
identified, two questions arise.
What is the intrinsic entropy cost of prescribing
an escape-speed distribution?
And does local convergence of the finite-horizon
projections imply convergence of their entropy
rates?
We shall see that the latter also depend on
the precision of the terminal constraints.

\subsection{An exact decomposition}

The pointwise exponential rate in \eqref{eq:pointwise-rate} suggests the leading entropy
cost $\tfrac12\int(\mu+\kappa)^2m(\dd\kappa)$ announced in \eqref{eq:intro-rate},
but the remaining finite-horizon terms must also be controlled. Define $S_T=S_\nu(T)$ and
\[
A_T=\int_0^T f_\nu(s)\log\frac{f_\nu(s)}{f_\mu(s)}\dd s.
\]
The logarithmic ratio is affine in $s$ and $\int s f_\nu(s)\dd s=pa/k$, so $A_T$ has
a finite limit. Substitution of \eqref{eq:sigma} into \eqref{eq:finite-cost} gives, whenever
the separate integrals are finite,

\begin{equation}\label{eq:decomposition}
\begin{split}
I_T={}&A_T+\frac T2\int(\mu+v)^2q_T(v)\dd v
+\int q_T(v)\log q_T(v)\dd v\\
&-\int q_T(v)\log\sinh(av)\dd v
-S_T\log\frac{2\sqrt T}{\sqrt{2\pi}}
-\mu aS_T+\frac{a^2S_T}{2T}.
\end{split}
\end{equation}
The differential-entropy term measures terminal concentration. The boundary logarithm
records the suppression of the live density near the absorbing barrier.

\begin{proposition}\label{th:cost}
Under the assumptions of Theorem~\ref{th:selection}, suppose additionally that
\begin{align*}
\int(\mu+v)^2q_T(v)\dd v&\longrightarrow\int(\mu+\kappa)^2m(\dd\kappa)<\infty,\\
T^{-1}\int q_T(v)\log q_T(v)\dd v&\longrightarrow0,\\
T^{-1}\int q_T(v)|\log\sinh(av)|\dd v&\longrightarrow0,
\end{align*}
with all terms finite for sufficiently large $T$. Then
\[
\lim_{T\to\infty}I_T/T=\frac12\int(\mu+\kappa)^2m(\dd\kappa).
\]
\end{proposition}
\begin{proof}
Divide \eqref{eq:decomposition} by $T$. The bounded term $A_T$ and all scalar terms
outside the integrals vanish after division; the assumptions handle the three integrals.
\end{proof}

These sufficient conditions separate weak convergence, which yields the local process limit, from control of the three integrals that enter the normalized cost.

\subsection{The intrinsic cost of a finite escape mixture}
An arbitrary sequence $q_T$ need not be the sequence of terminal laws of its local limit.
There is, however, a distinguished compatible choice: take the terminal laws of $\QQ_m$ itself.

\begin{theorem}\label{th:intrinsic-rate}
Let $m=\sum_{i=1}^n w_i\delta_{\kappa_i}$, with distinct $\kappa_i\ge0$, $w_i>0$ and $\sum_iw_i=c$.
Let $q_T^{(m)}$ be the unnormalized density of $V_T$ on $\{\tau>T\}$ under $\QQ_m$.
The entropy projection with data $(f_\nu|_{(0,T]},q_T^{(m)})$ is exactly $\QQ_{m,T}$.
Its finite cost is nondecreasing in $T$, and, for every $\mu\in\mathbb R$,
\begin{equation}\label{eq:intrinsic-rate}
\lim_{T\to\infty}T^{-1}\ent{\QQ_{m,T}}{\PP_{\mu,T}}
=\frac12\sum_{i=1}^n w_i(\mu+\kappa_i)^2.
\end{equation}
\end{theorem}

\begin{proof}
The likelihood \eqref{eq:full-density} is a function of $Y_T$, so Proposition~\ref{prop:projection}
identifies $\QQ_{m,T}$ as the projection for its own observable law (its cost is finite
by \eqref{eq:mixture-entropy}--\eqref{eq:zero-component} below). Monotonicity follows
from data processing under restriction to increasing $\sigma$-fields.
Also $q_T^{(m)}(v)\dd v\Rightarrow m$: for any bounded continuous test function,
the contribution of paths eventually absorbed tends to zero, while dominated convergence
on survival uses $V_T\to K$. These are therefore compatible terminal laws realizing the
same local limit as in Theorem~\ref{th:selection}.

For the rate, first consider a finite probability mixture $Q=\sum_j\alpha_j Q_j$.
If $P$ is a common reference and the component entropies are finite, then
\begin{equation}\label{eq:mixture-entropy}
0\le\sum_j\alpha_j\ent{Q_j}{P}-\ent{Q}{P}
=\sum_j\alpha_j\ent{Q_j}{Q}\le-\sum_j\alpha_j\log\alpha_j.
\end{equation}
The equality follows by expanding logarithms. The upper bound follows from
$\mathrm dQ_j/\mathrm dQ\le1/\alpha_j$. The difference is the mutual information between the component
label and the observed path, hence is bounded independently of the observation horizon.
It remains to compute the component rates.

The absorbed component has finite full entropy:
\begin{equation}\label{eq:positive-cost}
\ent{\PP_k}{\PP_\mu}
=a(k-\mu)-\tfrac12(k^2-\mu^2)\EE_k\tau
=\frac{a(k-\mu)^2}{2k}.
\end{equation}
Its restrictions therefore have zero entropy rate.

For $\kappa>0$, the likelihood relative to $\PP_{-\kappa,T}$ is bounded by
$1/u_\kappa(0)$, so
$0\le\ent{\RR_{\kappa,T}}{\PP_{-\kappa,T}}\le\log(1/u_\kappa(0))$.
On surviving paths the change between the Brownian references yields
\begin{align}
\ent{\RR_{\kappa,T}}{\PP_{\mu,T}}
={}&\ent{\RR_{\kappa,T}}{\PP_{-\kappa,T}}
-(\mu+\kappa)\EE_{\RR_\kappa}X_T
+\tfrac12(\mu^2-\kappa^2)T.\label{eq:positive-component}
\end{align}
The same bounded likelihood gives
\[
\EE_{\RR_\kappa}|X_T/T+\kappa|
\le u_\kappa(0)^{-1}\EE|W_T/T|=O(T^{-1/2}),
\]
using the unrestricted drift-$-\kappa$ path on the right and dropping its survival indicator.
After division by $T$, \eqref{eq:positive-component} tends to $(\mu+\kappa)^2/2$.

For $\kappa=0$, put $D_T=a-X_T$ under $\RR_0$. From \eqref{eq:escape-density},
\begin{equation}\label{eq:zero-component}
\ent{\RR_{0,T}}{\PP_{\mu,T}}
=\frac{\mu^2T}{2}+\mu(\EE D_T-a)+\EE\log(D_T/a).
\end{equation}
Here $D_T\stackrel d=|ae_1+W_T^{(3)}|$, so $\EE D_T=O(\sqrt T)$.
Also $D_T/\sqrt T\stackrel d=|G+(a/\sqrt T)e_1|$, $G\sim N(0,I_3)$.
For $T\ge1$ these Gaussian vectors have uniformly bounded densities and second moments.
Their negative logarithmic moments are bounded by a constant times
$\int_0^1r^2|\log r|\dd r$, and their positive logarithmic moments by their second moments.
Consequently $\EE\log(D_T/a)=\tfrac12\log T+O(1)$. Equation~\eqref{eq:zero-component}
has rate $\mu^2/2$. All component entropies are finite; applying \eqref{eq:mixture-entropy}
with weights $p,w_1,\ldots,w_n$ proves \eqref{eq:intrinsic-rate}.
\end{proof}

Unlike Proposition~\ref{th:cost}, the present result
does not require direct control of the logarithmic
terms in the terminal-speed densities.
Instead, the rate is obtained from the finite-mixture
representation of the limiting path law.
In particular, no passage from weak convergence of
the terminal laws to convergence of expectations
involving logarithmic terms is required.
It also shows that mixing a finite number of escape modes contributes only bounded
information beyond the weighted component costs. The theorem concerns finite mixtures;
Theorem~\ref{th:general-rate} below extends the rate formula to arbitrary mixing measures
by a different argument, which does not require control of this information.

A further consequence of \eqref{eq:intrinsic-rate}
is obtained by introducing the mean and variance
of the escape speed conditional on survival:
\[
\overline{\kappa}
=\frac{1}{c}\sum_{i=1}^n w_i\kappa_i,
\qquad
\sigma_\kappa^2
=\frac{1}{c}\sum_{i=1}^n
w_i(\kappa_i-\overline{\kappa})^2.
\]
The rate formula then reads
\begin{equation}\label{eq:rate-variance}
\lim_{T\to\infty}T^{-1}
\ent{\QQ_{m,T}}{\PP_{\mu,T}}
=
\frac{c}{2}(\mu+\overline{\kappa})^2
+\frac{c}{2}\sigma_\kappa^2.
\end{equation}
Thus, at fixed mean escape speed, dispersion of
the surviving velocities generates an additional
entropy rate, independent of the reference drift.
This extensive contribution should not be confused
with the bounded mutual information associated with
the component label in \eqref{eq:mixture-entropy}.

\subsection{A universal lower bound and arbitrary escape-speed laws}\label{sec:general-rate}
The rate \eqref{eq:intrinsic-rate} is not specific to finite mixtures. As a lower bound, it
is not even specific to class~(a).

\begin{proposition}[Universal lower bound]\label{prop:universal}
Let $\QQ$ be a probability law on the stopped path space under which
$K=\lim_{t\to\infty}(a-X_t)/t$ exists in $[0,\infty)$ almost surely on $\{\tau=\infty\}$, and
let $m(B)=\QQ(\tau=\infty,K\in B)$. Then, for every $\mu\in\mathbb R$,
\begin{equation}\label{eq:universal-rate}
\liminf_{T\to\infty}\frac1T\ent{\QQ|_{\mathcal F_T}}{\PP_{\mu,T}}
\ge\frac12\int_{[0,\infty)}(\mu+\kappa)^2\,m(\dd\kappa)\in[0,\infty].
\end{equation}
No assumption is made on the first-passage law of $\QQ$, nor on the form of its
likelihoods.
\end{proposition}
\begin{proof}
Since we are interested in the limit $T\to\infty$,
we may assume $T\ge1$. The entropy inequality below is trivial at horizons with infinite cost.
For $M>0$ put
$\varphi_M(v)=\min\{\tfrac12(\mu+v)^2,M\}$,
the quadratic rate function truncated at level $M$.
This is a bounded continuous function on $[0,\infty)$.
Define
\[
F_T=T\varphi_M(V_T)\ind_{\{\tau>T\}},
\]
a bounded $\mathcal F_T$-measurable functional.

The truncation serves two purposes: it avoids imposing
any moment assumption on the escape-speed law under
$\QQ$, and it preserves the integrability of the
exponential test under the reference law.
Without truncation, the quadratic test would exactly
cancel the Gaussian decay in \eqref{eq:sigma},
leaving a nonintegrable factor proportional to
$\sinh(av)$.

The entropy inequality used in the proof of
Theorem~\ref{prop:reference-independent} gives
\begin{equation}\label{eq:DV}
\ent{\QQ|_{\mathcal F_T}}{\PP_{\mu,T}}
\ge T\,\EE_{\QQ}\bigl[\varphi_M(V_T);\tau>T\bigr]-\log\EE_\mu e^{F_T}.
\end{equation}
Since $\varphi_M(v)-\tfrac12(\mu+v)^2=-[\tfrac12(\mu+v)^2-M]^+$, the explicit density
\eqref{eq:sigma}, together with $\sinh(av)\le e^{av}$ and $T\ge1$, yields
\begin{align*}
\EE_\mu e^{F_T}&\le1+\int_0^\infty e^{T\varphi_M(v)}\sigma_{\mu,T}(v)\dd v\\
&\le1+\sqrt{\frac{2T}{\pi}}\,e^{\mu a}\int_0^\infty
e^{av}\exp\bigl\{-[\tfrac12(\mu+v)^2-M]^+\bigr\}\dd v=1+C_M\sqrt T,
\end{align*}
where $C_M$ does not depend on $T$ and is finite
because, for sufficiently large $v$, the integrand
is proportional to
\[
\exp\{-v^2/2+(a-\mu)v\},
\]
which is integrable at infinity. Hence $T^{-1}\log\EE_\mu e^{F_T}\to0$. On the
other hand,
\[
\EE_{\QQ}\bigl[\varphi_M(V_T);\tau>T\bigr]
=\EE_{\QQ}\bigl[\varphi_M(V_T);\tau=\infty\bigr]
+\EE_{\QQ}\bigl[\varphi_M(V_T);T<\tau<\infty\bigr].
\]
The last term is at most $M\QQ(T<\tau<\infty)\to0$. Since $V_T\to K$ almost surely on
$\{\tau=\infty\}$, the first term tends to $\int\varphi_M\dd m$ by bounded convergence.
Dividing \eqref{eq:DV} by $T$ gives
$\liminf_{T\to\infty}T^{-1}\ent{\QQ|_{\mathcal F_T}}{\PP_{\mu,T}}\ge\int\varphi_M\dd m$, and
letting $M\to\infty$ proves \eqref{eq:universal-rate} by monotone convergence.
\end{proof}

The matching upper bound for the laws $\QQ_m$ rests on an estimate of the escape
components that is uniform in the speed.

\begin{lemma}\label{lem:escape-bound}
Let $\kappa\ge0$, $\mu\in\mathbb R$ and $T>0$, and put $D_T=a-X_T$. Then
\begin{align}
a+\kappa T\le\EE_{\RR_\kappa}D_T&\le\kappa T+\sqrt{a^2+3T},\label{eq:mean-distance}\\
\ent{\RR_{\kappa,T}}{\PP_{\mu,T}}&\le\frac T2(\mu+\kappa)^2
+(\kappa+|\mu|)\sqrt{a^2+3T}
+\log\Bigl(1+\frac{\kappa T+\sqrt{a^2+3T}}{a}\Bigr).\label{eq:escape-bound}
\end{align}
\end{lemma}
\begin{proof}
By \eqref{eq:escape-drift}, under $\RR_\kappa$ the distance satisfies
$D_t=a+\int_0^t\beta_\kappa(D_s)\dd s+B_t$ for a Brownian motion $B$, where
$\beta_\kappa(d)=\kappa\coth(\kappa d)$ if $\kappa>0$ and $\beta_0(d)=1/d$. Since
$\coth z\ge1$ and $z\coth z\le1+z$ for $z>0$, we have
\[
\kappa\le\beta_\kappa(d)\le\kappa+\frac1d,
\qquad d>0.
\]
The lower bound in \eqref{eq:mean-distance} follows by taking expectations in
$D_T\ge a+\kappa T+B_T$.

For the upper bound, let $\sigma_n=\inf\{t:D_t\ge n\}$, with $n>a$, and put
$u_n(t)=\EE_{\RR_\kappa}D_{t\wedge\sigma_n}^2$. By It\^o's formula,
\[
\mathrm d(D_t^2)
=(2D_t\beta_\kappa(D_t)+1)\dd t+2D_t\,\mathrm dB_t.
\]
The stopped stochastic integral is a square-integrable martingale on every
finite time interval, since $D_s\le n$ before $\sigma_n$. Taking expectations
in the stopped It\^o formula and using $d\,\beta_\kappa(d)\le1+\kappa d$ gives
\[
\begin{aligned}
u_n(t)
&\le a^2+3t+2\kappa\int_0^t
  \EE_{\RR_\kappa}[D_s\ind_{\{s<\sigma_n\}}]\dd s\\
&\le a^2+3t+2\kappa\int_0^t\sqrt{u_n(s)}\dd s
=:v_n(t),
\end{aligned}
\]
where the last inequality follows from
$D_s\ind_{\{s<\sigma_n\}}\le D_{s\wedge\sigma_n}$ and the Cauchy--Schwarz
inequality.

Then $v_n'\le3+2\kappa\sqrt{v_n}$, so that
$\zeta_n(t)=\sqrt{v_n(t)}-\kappa t$ satisfies
\[
\zeta_n'(t)\le\frac{3}{2\sqrt{v_n(t)}}
\le\frac{3}{2\zeta_n(t)}
\qquad\text{whenever }\zeta_n(t)>0.
\]
Since $z\mapsto(z^+)^2$ is continuously differentiable, with
$z^+=\max\{z,0\}$, we obtain
\[
\frac{\mathrm d}{\mathrm dt}(\zeta_n^+(t))^2
=2\zeta_n^+(t)\zeta_n'(t)\le3.
\]
Using $\zeta_n(0)=a$, integration gives
$(\zeta_n^+(t))^2\le a^2+3t$, and hence
\[
\sqrt{u_n(t)}\le\sqrt{v_n(t)}
\le\kappa t+\sqrt{a^2+3t}.
\]
By continuity and nonexplosion of the paths, $\sigma_n\to\infty$ almost surely.
Fatou's lemma, as $n\to\infty$, therefore gives
$\EE_{\RR_\kappa}D_T^2\le(\kappa T+\sqrt{a^2+3T})^2$, which implies the upper
bound in \eqref{eq:mean-distance} by Cauchy--Schwarz.

By \eqref{eq:escape-density} and Girsanov's likelihood
$\dd\PP_{0,T}/\dd\PP_{\mu,T}=\exp\{-\mu X_T+\mu^2T/2\}$ on $\{\tau>T\}$,
\begin{equation}\label{eq:escape-loglik}
\log\frac{\dd\RR_{\kappa,T}}{\dd\PP_{\mu,T}}
=\log\psi_\kappa(X_T)-\frac{\kappa^2T}{2}+\mu(D_T-a)+\frac{\mu^2T}{2}
\qquad\RR_\kappa\text{-almost surely.}
\end{equation}
For every $\kappa\ge0$ and $d>0$, we have
\[
\frac{\mathrm d}{\mathrm d d}\log\psi_\kappa(a-d)=\beta_\kappa(d).
\]
Since $\psi_\kappa(0)=1$ and $\beta_\kappa(d)\le\kappa+1/d$, integration gives,
for $d\ge a$,
\[
\log\psi_\kappa(a-d)
=\int_a^d\beta_\kappa(s)\dd s
\le\kappa(d-a)+\log(d/a).
\]
For $d<a$, positivity of $\beta_\kappa$ implies
$\log\psi_\kappa(a-d)\le0$. Consequently, for every $\kappa\ge0$,
\[
\log\psi_\kappa(X_T)\le\log(1+D_T/a)+\kappa D_T.
\]
The right-hand side of \eqref{eq:escape-loglik} therefore has an integrable
positive part, by \eqref{eq:mean-distance} and $\log(1+z)\le z$ for $z\ge0$.
The negative part of the log-likelihood is automatically integrable: for any
probability density $Z=\mathrm dQ/\mathrm dP$,
$\EE_Q[(\log Z)^-]=\int_{\{0<Z<1\}}-Z\log Z\,\mathrm dP\le1/e$.
Thus the entropy is finite and taking expectations is legitimate.
Jensen's inequality for the logarithm and \eqref{eq:mean-distance} give
\[
\begin{aligned}
\ent{\RR_{\kappa,T}}{\PP_{\mu,T}}
&\le\log\Bigl(1+\frac{\EE_{\RR_\kappa}D_T}{a}\Bigr)
+\kappa\,\EE_{\RR_\kappa}D_T\\
&\quad-\frac{\kappa^2T}{2}
+\mu\bigl(\EE_{\RR_\kappa}D_T-a\bigr)+\frac{\mu^2T}{2}.
\end{aligned}
\]
Here $\kappa\,\EE_{\RR_\kappa}D_T\le\kappa^2T+\kappa\sqrt{a^2+3T}$, and
$\mu(\EE_{\RR_\kappa}D_T-a)\le\mu\kappa T+|\mu|\sqrt{a^2+3T}$: use the upper bound in
\eqref{eq:mean-distance} if $\mu\ge0$ and the lower bound if $\mu<0$. Since
$\tfrac12\kappa^2+\mu\kappa+\tfrac12\mu^2=\tfrac12(\mu+\kappa)^2$, this is
\eqref{eq:escape-bound}.
\end{proof}

\begin{theorem}\label{th:general-rate}
Let $m$ be a finite measure on $[0,\infty)$ of mass $c$. For every $\mu\in\mathbb R$,
\begin{equation}\label{eq:general-rate}
\lim_{T\to\infty}T^{-1}\ent{\QQ_{m,T}}{\PP_{\mu,T}}
=\frac12\int_{[0,\infty)}(\mu+\kappa)^2\,m(\dd\kappa)\in[0,\infty].
\end{equation}
The costs are nondecreasing in $T$. They are finite
at some, equivalently every, horizon $T>0$ if and
only if $\int\kappa^2m(\dd\kappa)<\infty$.
In that case, $\QQ_{m,T}$ is the unique entropy
projection of $\PP_{\mu,T}$ onto its own observable law.
\end{theorem}
\begin{proof}
Under $\QQ_m$ the escape speed exists almost surely
on survival, with survivor measure $m$,
by \eqref{eq:joint-law}.
Proposition~\ref{prop:universal} therefore gives
the lower bound in \eqref{eq:general-rate}.

If $\int\kappa^2m(\dd\kappa)=\infty$, the right-hand
side of \eqref{eq:general-rate} is infinite, since
$(\mu+\kappa)^2\ge\kappa^2/2-\mu^2$
and $m$ has finite mass.
In fact, the entropy is then infinite at every
positive horizon.
Indeed, fix $T>0$. Under $\RR_\kappa$ we have
$\tau=\infty$ and, by Lemma~\ref{lem:escape-bound}
and Jensen's inequality,
\[
\EE_{\RR_\kappa}[V_T^2]
\ge(\EE_{\RR_\kappa}[V_T])^2
\ge\kappa^2.
\]
Let $q_T^{(m)}$ denote the survivor-speed density
under $\QQ_m$. By the mixture representation
and Tonelli's theorem,
\[
\int_0^\infty v^2q_T^{(m)}(v)\dd v
\ge\int_{[0,\infty)}
\EE_{\RR_\kappa}[V_T^2]\,m(\dd\kappa)
\ge\int_{[0,\infty)}\kappa^2m(\dd\kappa)
=\infty.
\]
If $\ent{\QQ_{m,T}}{\PP_{\mu,T}}$ were finite,
data processing for $Y_T$ would imply that
the cost~\eqref{eq:finite-cost} of the data
$(f_\nu|_{(0,T]},q_T^{(m)})$ is finite.
The argument at the beginning of the proof of
Theorem~\ref{prop:reference-independent} would
then give $\int v^2q_T^{(m)}(v)\dd v<\infty$,
a contradiction. This proves all assertions in the infinite-second-moment case.

Assume now that $\int\kappa^2m(\dd\kappa)<\infty$. Since $m$ has finite mass $c$, the
Cauchy--Schwarz inequality also gives
\[
\int\kappa\,m(\dd\kappa)
\le
\left(c\int\kappa^2m(\dd\kappa)\right)^{1/2}
<\infty.
\]
Relative to $\PP_{\mu,T}$, the density of
$\QQ_{m,T}$ is $Z=pZ^{(k)}+\int Z^{[\kappa]}m(\dd\kappa)$, where $Z^{(k)}$ and
$Z^{[\kappa]}$ are the densities of $\PP_{k,T}$ and $\RR_{\kappa,T}$; by
\eqref{eq:escape-density}, $Z^{[\kappa]}$ is jointly measurable in $\kappa$ and the path.
Since $z\mapsto z\log z$ is convex and $p+m([0,\infty))=1$, Jensen's inequality gives
\[
Z\log Z\le pZ^{(k)}\log Z^{(k)}+\int Z^{[\kappa]}\log Z^{[\kappa]}\,m(\dd\kappa).
\]
Since $z\log z\ge-1/e$, Tonelli's theorem applies
to the nonnegative shifted function
$z\log z+1/e$. Integrating with respect to
$\PP_{\mu,T}$ and cancelling the constant shift
gives
\begin{equation}\label{eq:convexity}
\ent{\QQ_{m,T}}{\PP_{\mu,T}}\le p\,\ent{\PP_{k,T}}{\PP_{\mu,T}}
+\int_{[0,\infty)}\ent{\RR_{\kappa,T}}{\PP_{\mu,T}}\,m(\dd\kappa).
\end{equation}
The first term is at most $p\,a(k-\mu)^2/(2k)$, by \eqref{eq:positive-cost} and data
processing. The integrand is bounded by \eqref{eq:escape-bound}, whose right-hand side is
$m$-integrable; hence the cost is finite for every $T$. Moreover, for $T\ge1$, using
$\sqrt{a^2+3T}/T\le\sqrt{a^2+3}$
and $\log(1+x)\le x$ for $x\ge0$, we obtain
\[
\frac1T\Bigl[(\kappa+|\mu|)\sqrt{a^2+3T}
+\log\Bigl(1+\frac{\kappa T+\sqrt{a^2+3T}}{a}\Bigr)
\Bigr]\le C(1+\kappa),
\]
with $C$ depending only on $a$ and $\mu$, and the left-hand side tends to zero as
$T\to\infty$ for each $\kappa$. Dominated convergence in \eqref{eq:convexity} gives
\[
\limsup_{T\to\infty}T^{-1}\ent{\QQ_{m,T}}{\PP_{\mu,T}}
\le\frac12\int_{[0,\infty)}(\mu+\kappa)^2\,m(\dd\kappa).
\]
Finally, the likelihood \eqref{eq:full-density} is a function of $Y_T$, so
Proposition~\ref{prop:projection} identifies $\QQ_{m,T}$ as the projection for its own
observable law as soon as its cost is finite, and monotonicity follows from data processing.
\end{proof}
For finitely supported $m$ this recovers \eqref{eq:intrinsic-rate}. The two proofs are of a different
nature: \eqref{eq:mixture-entropy} compares the cost of a finite mixture with the weighted
component costs up to a bounded term, whereas \eqref{eq:convexity} is one-sided and is
completed by the lower bound of Proposition~\ref{prop:universal}.

\begin{corollary}\label{cor:rate-min}
Let $\mu\in\mathbb R$.
\begin{enumerate}
\item[(i)] Among all laws satisfying the assumptions of Proposition~\ref{prop:universal}
with a given survivor measure $m$ of mass $c$, the law $\QQ_m$ attains the smallest possible lower asymptotic
entropy rate relative to $\PP_\mu$.
\item[(ii)] If $\mu\ge0$, then $\tfrac12\int(\mu+\kappa)^2m(\dd\kappa)\ge c\mu^2/2$ for every
measure $m$ of mass $c$ on $[0,\infty)$, with equality if and only if $m=c\delta_0$. Hence
type I is the unique minimizer of the entropy rate within the family $\{\QQ_m\}$, and a law
as in (i) whose lower entropy rate, the left-hand side of \eqref{eq:universal-rate}, is at
most $c\mu^2/2$ has survivor measure $c\delta_0$.
\item[(iii)] If $\mu<0$, then
$\tfrac12\int(\mu+\kappa)^2m(\dd\kappa)=0$
if and only if $m=c\delta_{|\mu|}$.
Hence type II, with $\kappa=|\mu|$, is the only
member of the family $\{\QQ_m\}$ with zero
entropy rate. Moreover, any law as in (i)
with zero lower asymptotic entropy rate
has survivor measure $c\delta_{|\mu|}$.
\end{enumerate}
\end{corollary}
\begin{proof}
Item (i) combines Proposition~\ref{prop:universal} and Theorem~\ref{th:general-rate}. For
(ii), $(\mu+\kappa)^2-\mu^2=\kappa(2\mu+\kappa)$ is nonnegative on $[0,\infty)$ and vanishes
only at $\kappa=0$ when $\mu\ge0$. For (iii), $(\mu+\kappa)^2$ vanishes only at
$\kappa=|\mu|$. The assertions in (ii) and (iii) for arbitrary laws follow from
Proposition~\ref{prop:universal}.
\end{proof}

Outside the classified family, uniqueness of the optimal escape-speed law does not
imply uniqueness of the path law: Proposition~\ref{prop:bessel-counter} and the
perturbations in \eqref{eq:perturbation} provide examples for positive and negative
reference drifts, respectively. For laws with the first-passage density $f_\nu$ and $\mu>0$,
the bound $c\mu^2/2$ also follows from \eqref{eq:universal-lower} below, which does not
require the existence of an escape speed.

\subsection{Recovery sequences and the price of terminal precision}
 We call a sequence of terminal constraints a recovery
sequence for $m$ if its entropy projections converge
locally to $\QQ_m$ and its normalized costs converge
to the intrinsic entropy rate of $\QQ_m$.
We first construct such sequences explicitly for
finitely supported escape-speed measures.
For a finite measure $m=\sum_iw_i\delta_{\kappa_i}$ as above and $\beta>0$, let
$\varepsilon_T=T^{-\beta}$. For $\kappa_i>0$ set $J_{i,T}=[\kappa_i,\kappa_i+\varepsilon_T]$;
for $\kappa_i=0$ set $J_{i,T}=[\varepsilon_T,2\varepsilon_T]$. For large $T$ these intervals
are disjoint. The densities
\begin{equation}\label{eq:windows}
q_T(v)=\frac{S_T}{c}\sum_i\frac{w_i}{\varepsilon_T}\ind_{J_{i,T}}(v)
\end{equation}
satisfy \eqref{eq:weak} and give finite costs. The second-moment term changes by
$O(\varepsilon_T)$, whereas both logarithmic terms in \eqref{eq:decomposition} are
$O(\log T)$. Since $S_T-c$ decays exponentially,
\begin{equation}\label{eq:polynomial-cost}
I_T=\frac T2\sum_iw_i(\mu+\kappa_i)^2+O(T^{1-\beta}+\log T).
\end{equation}
Thus elementary terminal constraints realize every finite mixture at its intrinsic rate.

The scale of the window is essential. Fix $r>0$ and instead prescribe
\begin{equation}\label{eq:exponential-window}
\varepsilon_T=e^{-rT},\qquad
q_T(v)=\frac{S_T}{\varepsilon_T}\ind_{[\varepsilon_T,2\varepsilon_T]}(v).
\end{equation}
The local limit remains $\QQ_{c\delta_0}$ by Theorem~\ref{th:selection}, but
\begin{equation}\label{eq:excess-rate}
\lim_{T\to\infty}I_T/T=c\left(\frac{\mu^2}{2}+2r\right).
\end{equation}
Indeed the quadratic term gives $c\mu^2/2$, while
$T^{-1}\int q_T\log q_T\to cr$. Since $\sinh(av)\sim av$ uniformly on the window,
$-T^{-1}\int q_T\log\sinh(av)\to cr$ as well. One extra cost comes from concentration
into an exponentially short interval, and the other from the vanishing reference density
at the barrier. Thus the asymptotic escape-speed law alone does not determine the
entropy rate of its finite-horizon approximations. The rate may retain information
about the exponentially fine scale at which a terminal constraint approaches its
limiting speed.
For comparison, an exponentially narrow window
$[\kappa,\kappa+e^{-rT}]$ around a strictly positive
speed $\kappa$ yields
\[
\lim_{T\to\infty}\frac{I_T}{T}
=\frac{c}{2}(\mu+\kappa)^2+cr.
\]
Indeed, the boundary logarithm remains bounded in
this case. The additional contribution at zero
speed is therefore a direct consequence of the
linear vanishing of the killed reference density
at the absorbing barrier.

A subtler distinction occurs at zero rate. If $\mu=-r_0<0$ and a single polynomial window
$[r_0,r_0+T^{-\beta}]$ as in \eqref{eq:windows} is placed at $r_0$, with $\beta>1/2$,
then the local limit is type II but
\begin{equation}\label{eq:zero-rate-gap}
I_T=c(\beta-\tfrac12)\log T+O(1).
\end{equation}

The quadratic contribution is $O(T^{1-2\beta})$, the boundary logarithm is bounded, and
the concentration and Gaussian-prefactor terms yield the displayed coefficient.
In contrast, the compatible terminal laws of the type-II process give costs converging
to its finite full entropy. Zero rate is therefore weaker than convergence of unscaled costs.
The exponent $\beta=1/2$ is critical: $T^{-1/2}$ is the scale of the fluctuations of $V_T$
under the reference conditional on survival. At $\beta=1/2$ the quadratic contribution tends to $c/6$ and the
logarithmic terms cancel, so that $I_T=O(1)$; for $\beta<1/2$ the quadratic contribution
dominates and $I_T\sim cT^{1-2\beta}/6$. At the critical scale, one can in fact identify
the limiting cost explicitly. Writing $c_\mu=1-e^{-2ar_0}$ and
$A_\infty=\lim_{T\to\infty}A_T$,
\eqref{eq:decomposition} gives
\[
\lim_{T\to\infty}I_T
=A_\infty+c\log\frac{c}{c_\mu}
+c\left(\frac16+\frac12\log(2\pi)\right).
\]
The first two terms constitute the full entropy
of the type-II law, as shown in the next section,
whereas
\[
\frac16+\frac12\log(2\pi)
=H\bigl(\mathcal U([0,1])\Vert\mathcal N(0,1)\bigr).
\]
Thus, even at the natural fluctuation scale,
a finite excess cost remains: the imposed conditional law of
$\sqrt T(V_T-r_0)$ is uniform on $[0,1]$ rather than asymptotically standard Gaussian
as under the reference conditional on survival.
Matching the fluctuation scale alone is not sufficient
to recover the unscaled intrinsic cost.

\section{Selection under a first-passage-only constraint}\label{sec:selection}

So far, the escape-speed distribution has been
prescribed alongside the first-passage law.
What happens if this second constraint is removed?
Can entropy minimization itself select an escape
mode, and what role does the reference drift
play in this selection?

\subsection{Leaving the terminal speed free}
If only the first-passage data up to $T$ are prescribed, the speed density in
\eqref{eq:finite-cost} is free subject to mass $S_\nu(T)$. Minimizing over that density gives
\begin{equation}\label{eq:free-speed}
q_T^{\rm free}(v)=\frac{S_\nu(T)}{S_\mu(T)}\sigma_{\mu,T}(v).
\end{equation}
The minimizing conditional speed law is exactly that of the reference given survival
until $T$. Writing $A_T$ as in Section~\ref{sec:cost}, the optimized cost is
\[
I_T^{\rm free}
=A_T+S_\nu(T)\log\frac{S_\nu(T)}{S_\mu(T)}.
\]

Indeed, writing
\[
\widehat q_T=\frac{q_T}{S_\nu(T)},
\qquad
\widehat\sigma_{\mu,T}
=\frac{\sigma_{\mu,T}}{S_\mu(T)},
\]
the survivor contribution decomposes as
\[
\begin{aligned}
\int_0^\infty q_T(v)
\log\frac{q_T(v)}{\sigma_{\mu,T}(v)}\dd v
&=S_\nu(T)\log\frac{S_\nu(T)}{S_\mu(T)}\\
&\quad+S_\nu(T)\ent{\widehat q_T}{\widehat\sigma_{\mu,T}}.
\end{aligned}
\]
The last term vanishes precisely when
$\widehat q_T=\widehat\sigma_{\mu,T}$.
Thus the reference drift re-enters when the
terminal-speed constraint is removed.

\begin{proposition}\label{prop:free-limit}
For $\nu<0$, the first-passage-only projections converge locally in total variation to
\[
\begin{cases}
\QQ_{c\delta_0},&\mu\ge0,\\
\QQ_{c\delta_{|\mu|}},&\mu<0.
\end{cases}
\]
For $\mu\ge0$ and $\mu<0$ these are respectively the type-I and type-II processes of
\cite{Mazzolo}.
\end{proposition}

\begin{proof}
It suffices to identify the weak limit of \eqref{eq:free-speed}.
If $\mu<0$, $S_\mu(T)$ tends to a positive number and the Brownian strong law, restricted
to survival, implies $V_T\to|\mu|$ in conditional probability. One can see this directly by
bounding the numerator of each deviation probability by its unrestricted Brownian probability.

If $\mu>0$, the killed kernel gives, for each fixed distance $y>0$,
\[
p_\mu(T;0,a-y)
\sim \frac{2ay e^{\mu(a-y)}}{\sqrt{2\pi}}\,
T^{-3/2}e^{-\mu^2T/2},
\]
while integration of the first-passage density yields
\[
S_\mu(T)\sim\frac{2ae^{\mu a}}{\mu^2\sqrt{2\pi}}\,
T^{-3/2}e^{-\mu^2T/2}.
\]
Thus the conditional distance density satisfies
\[
\frac{p_\mu(T;0,a-y)}{S_\mu(T)}\longrightarrow \mu^2y e^{-\mu y}.
\]
The limiting density integrates to one; Scheff\'e's lemma yields tightness of the
conditional distances and hence $V_T\to0$ in conditional probability.

If $\mu=0$, then
$S_0(T)\sim\sqrt{2/\pi}\,a/\sqrt T$.
With $D_T=a-X_T$ on $\{\tau>T\}$ and
$Z_T=D_T/\sqrt T$, the conditional density
of $Z_T$ given $\tau>T$ is
\[
\begin{aligned}
h_T(z)
&=\frac{\sqrt T\,p_0(T;0,a-z\sqrt T)}{S_0(T)}\\
&=\frac{\sqrt{2/\pi}}{S_0(T)}
e^{-a^2/(2T)-z^2/2}
\sinh(az/\sqrt T),\qquad z>0.
\end{aligned}
\]
Using $\sinh(az/\sqrt T)\sim az/\sqrt T$
and the above equivalent for $S_0(T)$, we obtain
pointwise convergence to the Rayleigh density
$ze^{-z^2/2}$. Since this limit integrates to one, Scheff\'e's lemma gives
tightness of $Z_T$; consequently $V_T=Z_T/\sqrt T\to0$ in conditional probability.
Multiplying these conditional laws by $S_\nu(T)\to c$ and applying Theorem~\ref{th:selection}
proves the result.
\end{proof}

The three reference regimes thus exhibit different
terminal-distance scales under conditioning on
survival: order one for $\mu>0$, diffusive order
$\sqrt T$ for $\mu=0$, and ballistic order $T$
for $\mu<0$. Nevertheless, the first two regimes
select the same limiting escape speed, namely zero.

\begin{remark}[First-passage conditioning of the time-homogeneous references]
\label{rem:fp-conditioning}

The preceding selection result extends to the time-homogeneous
references of Remark~\ref{rem:riccati} and to the escape laws.
By Proposition~\ref{prop:homogeneous-class}(iv), these are
exactly the mixtures
$\Rref=p_{\Rref}\PP_\kappa+(1-p_{\Rref})\RR_\kappa$,
with $\kappa\ge0$, $p_{\Rref}\in[0,1]$ and first-passage
density $g_{\Rref}=p_{\Rref}f_\kappa$. Thus $p_{\Rref}=p_{g_{\Rref}}$ is the weight $w$ of
Proposition~\ref{prop:homogeneous-class}(iv).
Put $\kappa_{\Rref}=\kappa$ if $p_{\Rref}<1$, the escape
speed of the surviving component, and $\kappa_{\Rref}=0$
if $p_{\Rref}=1$, that is, for $\Rref=\PP_\kappa$
with $\kappa\ge0$.
For instance, $\PP_\mu$ has $\kappa_{\Rref}=|\mu|$
if $\mu<0$ and $\kappa_{\Rref}=0$ if $\mu\ge0$,
while the drift $\kappa\tanh(\kappa x+\theta)$ gives
$\Rref=w_+\PP_\kappa+w_-\PP_{-\kappa}$,
$w_\pm=e^{\pm\theta}/(2\cosh\theta)$, so that
$p_{\Rref}=w_++w_-e^{-2a\kappa}$ and
$\kappa_{\Rref}=\kappa$.

Let $g$ be a possibly defective first-passage density,
$c_g=1-\int_0^\infty g(s)\dd s$, such that the
first-passage-only projections relative to $\Rref$
have finite cost at every horizon.
These projections converge locally in total variation to
\[
\QQ_{g,c_g\delta_{\kappa_{\Rref}}}
=\PP^g+c_g\RR_{\kappa_{\Rref}},
\]
whose drift is
$\partial_x\log H_{g,c_g\delta_{\kappa_{\Rref}}}$
on the live domain where
$H_{g,c_g\delta_{\kappa_{\Rref}}}>0$.

Indeed, if $p_{\Rref}=0$, admissibility forces $g=0$,
and the reference is unchanged by the projection.
We may therefore assume that $p_{\Rref}>0$.
Then $\dd\Rref|_{\mathcal F_T}/\dd\PP_{0,T}$
is a strictly positive function of $Y_T$, so that
the first-passage-only projection relative to $\Rref$
preserves the conditional path laws of $\PP_{0,T}$
given $Y_T$.
It is thus the projection of $\PP_{0,T}$ with absorbed
data $g|_{(0,T]}$ and survivor density
\[
q_T(v)=
\frac{1-\int_0^T g(s)\dd s}{\Rref(\tau>T)}
q_T^{\Rref}(v),
\]
where $q_T^{\Rref}$ is the (unnormalized) density of $V_T$ on
$\{\tau>T\}$ under $\Rref$; compare~\eqref{eq:free-speed}.
The corresponding cost relative to $\PP_{0,T}$ is finite:
the absorbed contribution is finite because
$\log(g_{\Rref}/f_0)$ is bounded on $(0,T]$, while
the survivor contribution is finite since $q_T$ is proportional to the
survivor density of $\Rref$, whose finite-horizon entropy is finite by
Girsanov, Lemma~\ref{lem:escape-bound} and entropy convexity.

If $0<p_{\Rref}<1$, then
$\Rref(\tau>T)\to1-p_{\Rref}>0$,
$\Rref(T<\tau<\infty)\to0$, and $V_T\to\kappa$
$\Rref$-almost surely on $\{\tau=\infty\}$.
If $p_{\Rref}=1$, the proof of
Proposition~\ref{prop:free-limit} applies with
$\mu=\kappa\ge0$.
In both cases
$q_T(v)\dd v\Rightarrow c_g\delta_{\kappa_{\Rref}}$,
and the extension of Theorem~\ref{th:selection}
to $g$ in Section~\ref{sec:classification} gives
the stated limit.

When $0<p_{\Rref}<1$, this limit can also be obtained
directly by full-path reweighting:

\[
\frac{\dd\QQ_{g,c_g\delta_{\kappa_{\Rref}}}}{\dd\Rref}
=\begin{cases}
 g(\tau)/g_{\Rref}(\tau),&\tau<\infty,\\[1mm]
 c_g/(1-p_{\Rref}),&\tau=\infty.
\end{cases}
\]

Indeed, $\Rref$ has the common first-passage bridges
and $\Rref(\cdot\mid\tau=\infty)=\RR_\kappa$.
This reweighting is the conditioning considered
in~\cite{Mazzolo,FrancoisElieMazzolo}.

In particular, conditioning on eternal survival
($g=0$) yields the escape law $\RR_{\kappa_{\Rref}}$.
Conditioning on a fixed hitting time $T^*$ produces
a point-mass hitting law, outside the class of
Theorem~\ref{th:classification}.
For references admitting first-passage bridges,
it is understood as bridge conditioning rather
than as a finite-entropy projection, and it gives
the common first-passage bridge drift
$-1/(a-x)+(a-x)/(T^*-t)$, $t<T^*$.

Let $\Sref$ be a second law of this family, and
assume $p_{\Rref},p_{\Sref}>0$, so that first-passage
conditioning is admissible in both directions
at every finite horizon.
By the limit above, conditioning $\Rref$ on
$g_{\Sref}$ recovers $\Sref$ if and only if
$p_{\Sref}=1$ or $\kappa_{\Rref}=\kappa_{\Sref}$.
Consequently, $\Rref$ and $\Sref$ form a reciprocal
pair in the sense of~\cite[Appendix~B]{FrancoisElieMazzolo}
if and only if $\kappa_{\Rref}=\kappa_{\Sref}$.
Examples are two tanh-drift laws with the same
parameter $\kappa$, the law $\PP_{-\kappa}$ and
a tanh-drift law with parameter $\kappa$, and a
Brownian law with nonnegative drift paired with
a taboo law of drift $-1/(\ell-x)$, $\ell>a$.
Brownian laws with distinct negative drifts do
not form reciprocal pairs.

This characterization also clarifies the conditioning
formulas of~\cite{FrancoisElieMazzolo}.
For $\mu<0$, the first-passage density of the
tanh-drift law $\Sref$ is
$g_{\Sref}=w_+f_\kappa+w_-f_{-\kappa}
=p_{\Sref}f_\kappa$,
and conditioning $\PP_\mu$ on it gives
\[
p_{\Sref}\PP_\kappa+(1-p_{\Sref})\RR_{|\mu|},
\]
with drift
\[
b(x,t)=\partial_x\log\bigl[
p_{\Sref}e^{\kappa x-\kappa^2t/2}
+(1-p_{\Sref})\psi_{|\mu|}(x)e^{-\mu^2t/2}
\bigr],
\]
which reduces to $\kappa\tanh(\kappa x+\theta)$
if and only if $|\mu|=\kappa$.
\footnote{This corrects the corresponding entry
of Table~II, Eqs.~(66)--(69) and Fig.~1
of~\cite{FrancoisElieMazzolo}: the factor $(a-x)/a$
of Eq.~(64) of that reference was omitted when the
relevant integral was evaluated.
The other sixteen entries of Tables~I and~II agree
with the limit
$\QQ_{g,c_g\delta_{\kappa_{\Rref}}}$.}

\end{remark}

The surviving components of these limits are classical. For $\mu>0$, the reference
conditioned on $\{\tau>T\}$ converges locally, as $T\to\infty$, to the $Q$-process of
Brownian motion with drift killed at $a$, which is $\RR_0$ whatever $\mu>0$, and
$\mu^2ye^{-\mu y}$ is the corresponding Yaglom limit of the distance to the
barrier~\cite{MSM94,CMSM}. For $\mu=0$ the Rayleigh law is the endpoint law of the Brownian
meander~\cite{DIM77}, and for $\mu<0$ the limit is $\RR_{|\mu|}$ itself.
Proposition~\ref{prop:free-limit} embeds these limits in the entropy-projection framework,
together with the absorbed component, which is reweighted to the target law $f_\nu$ instead
of being conditioned away. The selection table and the distinction between finite full
entropy and minimal entropy rate in Section~\ref{sec:fullrate} are specific to this setting.

For positive reference drift the surviving reference endpoints are tight, but the local
limit has a Bessel escape component whose distance grows diffusively. There is no
contradiction: the terminal observation time and the fixed-time local limit are taken in
different orders. The ratio estimate, not a direct identification of those endpoint
distributions, produces the taboo mode.

\subsection{Finite full entropy versus minimum entropy rate}\label{sec:fullrate}
The three processes also have a variational interpretation, provided the level at which
entropy is minimized is specified.

For a positive target drift $\nu>0$, all target mass is absorbed. Reweighting the reference
by $f_\nu(\tau)/f_\mu(\tau)$ on finite hitting times gives the canonical $\PP_\nu$,
because the conditional first-passage bridges are the same. Proposition~\ref{prop:projection}
and the calculation in \eqref{eq:positive-cost} show that it is the unique full-path minimizer,
with cost $a(\nu-\mu)^2/(2\nu)$. 
 At $\nu=0$ the same reweighting defines $\PP_0$.
However, since $\EE_0\tau=\infty$,
\[
\ent{\PP_0}{\PP_\mu}
=-a\mu+\frac{\mu^2}{2}\EE_0\tau
=\infty,\qquad \mu\ne0.
\]
By data processing for the extended hitting time,
every law with the target hitting distribution
then has infinite full entropy.
If $\mu=0$, the reference itself is the unique
zero-cost minimizer.

Return to $\nu=-k<0$. If $\mu\ge0$, every law with the target hitting distribution puts
mass $c>0$ on the reference-null event $\{\tau=\infty\}$ and has infinite full entropy.
For $\mu>0$, data processing for the survival indicator nevertheless gives, for every such law $\QQ$,
\begin{equation}\label{eq:universal-lower}
\liminf_{T\to\infty}\frac1T\ent{\QQ_T}{\PP_{\mu,T}}\ge\frac{c\mu^2}{2}.
\end{equation}

Indeed, applying data processing to the survival
indicator $\ind_{\{\tau>T\}}$ gives
\[
\begin{aligned}
\ent{\QQ_T}{\PP_{\mu,T}}
\ge{}&
S_\nu(T)\log\frac{S_\nu(T)}{S_\mu(T)}\\
&+(1-S_\nu(T))
\log\frac{1-S_\nu(T)}{1-S_\mu(T)}.
\end{aligned}
\]
Since $S_\nu(T)\to c>0$ and
$-T^{-1}\log S_\mu(T)\to\mu^2/2$ for $\mu>0$,
division by $T$ proves \eqref{eq:universal-lower}. Type I attains
this bound by Theorem~\ref{th:intrinsic-rate}. By Corollary~\ref{cor:rate-min}, it is
the unique rate minimizer within the family $\{\QQ_m\}$, that is, within class~(a) of
Theorem~\ref{th:classification}; moreover, any law with the target hitting distribution
that has an escape speed and attains the rate $c\mu^2/2$ has survivor measure $c\delta_0$.
Type I is nevertheless not the unique rate minimizer among all path laws, as
Proposition~\ref{prop:bessel-counter} shows.

At the critical reference drift $\mu=0$, the same
Bernoulli lower bound, together with
$S_0(T)\sim\sqrt{2/\pi}\,a/\sqrt T$, yields
\[
\liminf_{T\to\infty}
\frac{\ent{\QQ_T}{\PP_{0,T}}}{\log T}
\ge\frac{c}{2}
\]
for every law with the target hitting distribution.
On the other hand, \eqref{eq:zero-component}
and the finite-mixture identity
\eqref{eq:mixture-entropy} give
\[
\ent{\QQ_{c\delta_0,T}}{\PP_{0,T}}
=\frac{c}{2}\log T+O(1).
\]
Thus type I also attains the optimal logarithmic
growth rate at zero reference drift, although its
full entropy is infinite and its linear entropy
rate vanishes.

If $\mu=-r_0<0$, write $p_\mu=e^{-2ar_0}$ and $c_\mu=1-p_\mu$. The extended
hitting law of the reference now has positive surviving mass, so the target law can
be imposed with finite full entropy. The unique minimizer preserves the conditional law on $\{\tau=\infty\}$,
namely $\RR_{r_0}$, and the first-passage bridges, which, mixed against $f_\nu$, give
$p\PP_k$. It is therefore type II, $\QQ_{c\delta_{r_0}}$, with cost
\begin{align}
\ent{\QQ_{c\delta_{r_0}}}{\PP_\mu}
&=\int_0^\infty f_\nu(s)\log\frac{f_\nu(s)}{f_\mu(s)}\dd s
+c\log\frac{c}{c_\mu}\label{eq:typeII-entropy}\\
&=p\log\frac{p}{p_\mu}+c\log\frac{c}{c_\mu}
+p\frac{a(k-r_0)^2}{2k}.\nonumber
\end{align}
The second expression follows by separating the absorption indicator from its conditional
first-passage law. It makes nonnegativity transparent: the first two terms form a Bernoulli
relative entropy, and the last is the weighted entropy of the absorbed Brownian component.

The finite-time costs for the compatible terminal
laws of this process satisfy
\[
\ent{\QQ_{c\delta_{r_0},T}}{\PP_{\mu,T}}
\uparrow
\ent{\QQ_{c\delta_{r_0}}}{\PP_\mu}
\qquad (T\to\infty),
\]
by continuity of relative entropy along increasing
$\sigma$-fields. The limit is given by \eqref{eq:typeII-entropy}.
Here the finite-horizon laws are restrictions of
a single full-path law, in contrast to the arbitrary
terminal approximations considered above.

Any finite-full-entropy compatible law must have survivor speed $r_0$, because absolute
continuity excludes all other asymptotic speeds. Such laws need not coincide with the
minimizer, as shown below. If $\nu\ne\mu$, the canonical $\PP_\nu$ instead has infinite
full entropy and finite-time rate $c(\nu-\mu)^2/2$.

The selection principles can be summarized in Table~\ref{tab:selection}.
\begin{table}[!htbp]
\centering
\caption{Selection principles for Brownian first-passage targets}\label{tab:selection}
\small
\begin{tabular}{@{}lll@{}}
\toprule
Target drift & Reference drift & Selected law \\
\midrule
$\nu>0$ & any $\mu\in\mathbb R$ & canonical $\PP_\nu$ \\
$\nu=-k<0$ & $\mu\ge0$ & type I $\QQ_{c\delta_0}$ \\
$\nu=-k<0$ & $\mu<0$ & type II $\QQ_{c\delta_{|\mu|}}$ \\
\bottomrule
\end{tabular}
\end{table}
\FloatBarrier

The first and third rows concern unique minimizers of \emph{finite full entropy}.
The second row describes the local limit of first-passage-only finite-horizon projections:
for $\mu>0$ the type-I law attains the optimal entropy \emph{rate}; it is the unique rate
minimizer within class~(a), but not among all path laws
(Proposition~\ref{prop:bessel-counter}). At $\mu=0$ it has zero linear entropy rate
but attains the optimal logarithmic growth
rate $c/2$.
The critical target $\nu=0$ is excluded from the table because full-entropy finiteness
requires separate care.

\begin{figure}[!htbp]
\centering
\includegraphics[width=\textwidth]{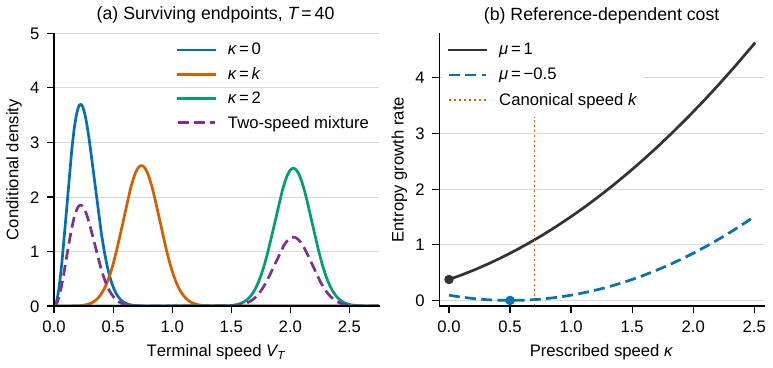}
\caption{Exact formulas for $a=1$, $\nu=-0.7$. All four target laws in panel (a) have the same conditional first-passage
density $f_\nu/p=f_{0.7}$ (first-passage duality~\cite{KrapivskyRedner2018}).
(a) Conditional terminal speed
densities at $T=40$, for $m=c\delta_0$, $c\delta_{0.7}$, $c\delta_2$, and
$\tfrac c2(\delta_0+\delta_2)$. These are obtained from
$q_T^{(m)}(v)=\sigma_{0,T}(v)H_m(a-vT,T)$ and divided by $S_\nu(T)$.
(b) The single-speed entropy rate $c(\mu+\kappa)^2/2$ for references $\mu=1$ and
$\mu=-0.5$. Their minima occur at zero and $0.5$, respectively. The curves are analytic
evaluations, not Monte Carlo estimates.}\label{fig:selection}
\end{figure}

Figure~\ref{fig:selection} illustrates the distinction between common first-passage data,
different terminal speed laws, and reference-dependent entropy costs using exact formulas.

\FloatBarrier
\section{Limits of identification by first-passage and escape-speed data}\label{sec:limits}

To what extent can a stochastic process be
identified from its first-passage distribution,
its escape-speed distribution, and its entropy
growth rate?
The preceding classification and selection results
naturally raise this question.
We now examine the limits of such identification
and the role of the conditional bridge structure
in ensuring uniqueness.

\subsection{Equal data and equal rates need not give equal path laws}

The following example shows that distinct path
laws may share the same first-passage and
escape-speed distributions, even when both
attain the minimal entropy rate.

\begin{proposition}\label{prop:bessel-counter}
Let $\rho^{(d)}$ be a Bessel process of dimension $d>2$
started at $a$, and let $\RR^{(d)}$ denote the law
of $X_t=a-\rho_t^{(d)}$.
The distinct laws
$\QQ^{(3)}=p\PP_k+c\RR^{(3)}$ and
$\QQ^{(5)}=p\PP_k+c\RR^{(5)}$
have the same law of $Y$, with survivor measure $c\delta_0$.
For every $\mu\in\mathbb R$, both have entropy rate
$c\mu^2/2$ relative to $\PP_\mu$, attaining the
universal lower bound~\eqref{eq:universal-rate}
for this survivor measure.
For $\mu\ge0$, this rate is also optimal among all laws
with the prescribed first-passage density, by
\eqref{eq:universal-lower} for $\mu>0$ and nonnegativity for $\mu=0$.
\end{proposition}

\begin{proof}
The two Bessel processes never reach zero and have zero linear speed, by their radial
Brownian representations. Thus their mixtures have the asserted observable law; their
conditional survivor laws are different, since $\EE[(\rho_t^{(d)})^2]=a^2+dt$.

For dimension five, let $D_s=a-X_s$ denote the distance to the barrier under the killed
zero-drift reference $\PP_0$, up to $\tau$. Localized Girsanov transformation and
It\^o's formula give the following density on $\mathcal F_T$:
\[
\frac{\dd\RR^{(5)}_T}{\dd\PP_{0,T}}
=\ind_{\{\tau>T\}}\left(\frac{D_T}{a}\right)^2
\exp\!\left[-\int_0^T\frac{\dd s}{D_s^2}\right],
\]
where the integral is evaluated on $\{\tau>T\}$. To justify the change of measure, one first stops
the distance process upon leaving $(1/n,n)$,
where the drift is bounded. The localization can
then be removed by monotone convergence on the
events of no exit before $T$, since the BES(5)
diffusion is nonexplosive and does not hit zero. Under $\RR^{(5)}$, the
distance process is $\rho^{(5)}$, satisfying
$\dd\rho_s^{(5)}=2(\rho_s^{(5)})^{-1}\dd s+\dd W_s$. Hence
\[
\dd\log\frac{\rho_s^{(5)}}a
=\frac{\dd W_s}{\rho_s^{(5)}}
+\frac{3\dd s}{2(\rho_s^{(5)})^2}.
\]
The inverse-square estimates below make the stochastic integral integrable with zero
mean. Taking expectations in the log-likelihood therefore yields the exact identity
\[
\ent{\RR^{(5)}_T}{\PP_{0,T}}
=2\EE_{\RR^{(5)}}\int_0^T\frac{\dd s}{(\rho_s^{(5)})^2}.
\]

Indeed, using the radial representation
$\rho_s^{(5)}\stackrel{d}{=}|ae_1+B_s^{(5)}|$,
the identity $x^{-1}=\int_0^\infty e^{-ux}\dd u$
for $x>0$, and Tonelli's theorem, we obtain,
for $s>0$,
\[
\begin{aligned}
\EE_{\RR^{(5)}}[(\rho_s^{(5)})^{-2}]
&=\int_0^\infty
\EE_{\RR^{(5)}}[e^{-u(\rho_s^{(5)})^2}]\dd u\\
&=\int_0^\infty(1+2us)^{-5/2}
\exp\!\left[-\frac{ua^2}{1+2us}\right]\dd u\\
&\le\frac1{3s}.
\end{aligned}
\]

Also, the generator of BES(5) satisfies
$\mathcal L_5(r^{-2})=-r^{-4}$, so the positive process
$(\rho_s^{(5)})^{-2}$ is a supermartingale and
$\EE_{\RR^{(5)}}(\rho_s^{(5)})^{-2}\le a^{-2}$.
Consequently,
\[
0\le\ent{\RR^{(5)}_T}{\PP_{0,T}}
\le2\int_0^T\min\!\left\{a^{-2},(3s)^{-1}\right\}\dd s
=O(\log T).
\]
The change to drift $\mu$ adds
$\mu^2T/2+\mu(\EE_{\RR^{(5)}}\rho_T^{(5)}-a)$.
Since $\EE_{\RR^{(5)}}\rho_T^{(5)}\le\sqrt{a^2+5T}=O(\sqrt T)$,
the component entropy rate is $\mu^2/2$. For dimension three this follows from
\eqref{eq:zero-component}. The finite-mixture identity \eqref{eq:mixture-entropy}
and the zero rate of $\PP_k$ prove the result.
\end{proof}

The two mixtures $\QQ^{(3)}$ and $\QQ^{(5)}$
can nevertheless be distinguished at a finer
entropy scale.
Indeed, the integral representation above also gives
\[
\frac{e^{-a^2/(2s)}}{3s}
\le
\EE_{\RR^{(5)}}(\rho_s^{(5)})^{-2}
\le\frac1{3s},
\]
since $u/(1+2us)\le1/(2s)$.
Consequently,
\[
\EE_{\RR^{(5)}}(\rho_s^{(5)})^{-2}
=\frac1{3s}+O(s^{-2})
\]
as $s\to\infty$, and hence
\[
\ent{\RR_T^{(5)}}{\PP_{0,T}}
=\frac23\log T+O(1).
\]
Combining this estimate with
\eqref{eq:zero-component} and
\eqref{eq:mixture-entropy}, we obtain
\[
\begin{aligned}
\ent{\QQ_T^{(3)}}{\PP_{0,T}}
&=\frac c2\log T+O(1),\\
\ent{\QQ_T^{(5)}}{\PP_{0,T}}
&=\frac{2c}{3}\log T+O(1).
\end{aligned}
\]
Thus, at zero reference drift, both laws have
vanishing linear entropy rate, but of these two laws
only $\QQ^{(3)}$ attains the optimal logarithmic
growth rate established in
Section~\ref{sec:fullrate}.
The logarithmic scale detects a difference in
the survivor dynamics that is invisible at the
linear scale.

\begin{remark}[The Bessel family]\label{rem:bessel-family}
For every real dimension $d>2$, the mixture
$\QQ^{(d)}=p\PP_k+c\RR^{(d)}$ has the same law of $Y$
as $\QQ^{(3)}$.
Indeed, BES($d$) never reaches zero and has zero
linear speed, the latter following from the maximal
inequality for the nonnegative submartingale
$(\rho_t^{(d)})^2$, with expectation $a^2+dt$,
applied along dyadic horizons.

Under $\RR^{(d)}$, the distance process has drift
$(d-1)/(2\rho)$, and the localized Girsanov argument
used for dimension five gives a density which is zero on $\{\tau\le T\}$
and satisfies, on $\{\tau>T\}$,
\[
\log\frac{\dd\RR^{(d)}_T}{\dd\PP_{0,T}}
=\frac{d-1}{2}\log\frac{D_T}{a}
-\frac{(d-1)(d-3)}{8}
\int_0^T\frac{\dd s}{D_s^2}.
\]
It\^o's formula under $\RR^{(d)}$, together with
the inverse-square estimates below, which make
the stochastic integral square-integrable,
then yields
\[
\ent{\RR^{(d)}_T}{\PP_{0,T}}
=\frac{(d-1)^2}{8}
\EE_{\RR^{(d)}}\int_0^T
(\rho_s^{(d)})^{-2}\dd s.
\]

The Laplace transform of the squared Bessel process,
\[
\EE_{\RR^{(d)}}[e^{-u(\rho_s^{(d)})^2}]
=(1+2us)^{-d/2}
\exp[-ua^2/(1+2us)],\qquad u\ge0,
\]
yields, as above,
\[
\frac{e^{-a^2/(2s)}}{(d-2)s}
\le
\EE_{\RR^{(d)}}[(\rho_s^{(d)})^{-2}]
\le\frac{1}{(d-2)s}.
\]
Consequently,
$\EE_{\RR^{(d)}}[(\rho_s^{(d)})^{-2}]
=1/((d-2)s)+O(s^{-2})$ as $s\to\infty$.
For small $s$, the same integral representation,
after the substitution $z=(1+2us)^{-1}$, gives
\[
\EE_{\RR^{(d)}}[(\rho_s^{(d)})^{-2}]
=\frac1{2s}\int_0^1
z^{d/2-2}e^{-a^2(1-z)/(2s)}\dd z,
\]
which remains bounded as $s\downarrow0$,
as seen by splitting the integral at $z=1/2$.

By~\eqref{eq:mixture-entropy}, we therefore obtain
\[
\begin{aligned}
\ent{\QQ^{(d)}_T}{\PP_{0,T}}
&=\frac{c(d-1)^2}{8(d-2)}\log T+O(1)\\
&=\left[\frac c2+
\frac{c(d-3)^2}{8(d-2)}\right]\log T+O(1).
\end{aligned}
\]
As in Proposition~\ref{prop:bessel-counter},
changing the reference drift to $\mu$ gives
the same linear entropy rate $c\mu^2/2$
for every $d>2$.

Within this family, the optimal logarithmic
coefficient $c/2$ is attained only for $d=3$.
This agrees with the reciprocal characteristic
\eqref{eq:reciprocal} below, which vanishes among
the nonabsorbing Bessel drifts only for $d=3$.
Both the log-likelihood and the reciprocal
characteristic involve the factor $(d-1)(d-3)$.
\end{remark}

There is a related distinction in the finite-entropy regime. Let $\QQ_{\mathrm{II}}=\QQ_{c\delta_{|\mu|}}$
with $\mu<0$. Write $\EE_{\mathrm{II}}$ for expectation under $\QQ_{\mathrm{II}}$. If a bounded nonzero $F$ satisfies $\EE_{\mathrm{II}}[F\mid Y]=0$ and
$|\varepsilon|\|F\|_\infty<1$, then
\begin{equation}\label{eq:perturbation}
\mathrm d\QQ_\varepsilon=(1+\varepsilon F)\dd \QQ_{\mathrm{II}}
\end{equation}
preserves the law of $Y$. Its entropy is finite, and
\[
\ent{\QQ_\varepsilon}{\PP_\mu}
=\ent{\QQ_{\mathrm{II}}}{\PP_\mu}+\ent{\QQ_\varepsilon}{\QQ_{\mathrm{II}}}.
\]
To construct a nontrivial $F$, take $b<a$ and $s>0$, put
$A=\ind_{\{\tau>s,X_s<b\}}$, and set $F=A-\EE_{\mathrm{II}}[A\mid Y]$.
Since $A\in\{0,1\}$, we have $F\ne0$ as soon as $0<\EE_{\mathrm{II}}[A\mid Y]<1$ with positive
probability. Given $\tau=u\in(s,\infty)$, the path is a first-passage bridge, under which
$X_s$ has a positive density on $(-\infty,a)$. Thus $0<\EE_{\mathrm{II}}[A\mid Y]<1$ on
$\{s<\tau<\infty\}$, an event of positive $\QQ_{\mathrm{II}}$-probability.
The entropy identity follows by integrating the logarithmic chain rule under $\QQ_\varepsilon$. Indeed, $\log(\mathrm d\QQ_{\mathrm{II}}/\mathrm d\PP_\mu)$ is a function of $Y$ almost surely under $\QQ_{\mathrm{II}}$, so its expectation is unchanged by the perturbation. For $\varepsilon\ne0$, a nontrivial $F$ gives
$\QQ_\varepsilon\ne \QQ_{\mathrm{II}}$ and hence
$\ent{\QQ_\varepsilon}{\QQ_{\mathrm{II}}}>0$. Thus type II is the unique entropy minimizer,
although other laws with the same joint observable law have finite full entropy
and therefore also have zero linear entropy rate.
By Theorem~\ref{th:classification}, a law with the same observable law as $\QQ_m$ but
different from $\QQ_m$ must, at some horizon, either fail absolute continuity relative
to the reference or have a likelihood that is not a function of $Y_T$. The mixture $\QQ^{(5)}$
and the nontrivial perturbations \eqref{eq:perturbation} are locally absolutely continuous
and illustrate the latter possibility.

\subsection{Interior bridge structure and the boundary convention}
For a smooth unit-noise drift $b$, the one-dimensional reciprocal characteristic is
\begin{equation}\label{eq:reciprocal}
F_b=\partial_t b+\tfrac12\partial_x(b^2+\partial_xb).
\end{equation}
This characteristic and its relation to bridge structure are studied in
\cite{Clark,Thieullen,HildebrandtRoelly}; common-bridge transformations also appear in
\cite{BenjaminiLee,Fitzsimmons}. For $b_m=\partial_x\log H_m$, the heat equation implies
$F_{b_m}=0$ in $x<a,t>0$. Indeed, if $u=\log H_m$, then
$u_t+\tfrac12(u_{xx}+u_x^2)=0$, and differentiation in $x$ gives \eqref{eq:reciprocal}
with zero right-hand side. In contrast, the BES(5) escape drift $-2/(a-x)$ has
$F_b=2/(a-x)^3$, consistent with its path-dependent likelihood above. More generally, the escape drift associated with
a Bessel process of dimension $d\ge2$,
\[
b_d(x)=-\frac{d-1}{2(a-x)},
\]
has reciprocal characteristic
\[
F_{b_d}=\frac{(d-1)(d-3)}{4(a-x)^3}.
\]
Thus dimension three is singled out among
the nonabsorbing Bessel escape processes
by its zero reciprocal characteristic.
Theorem~\ref{th:classification} is a global counterpart of these local computations: it
identifies all laws whose finite-horizon likelihoods preserve the reference bridges given
$Y_T$.

These interior statements must not be identified with membership in the entire reciprocal
class of the stopped reference. Ordinary reciprocal classes on a fixed interval are mixtures
of bridges indexed by endpoint positions and can contain non-Markov laws; see \cite{LRZ}.
In our problem, the absorbed likelihood is
\[
\frac{f_\nu(\tau)}{f_\mu(\tau)}
=e^{a(\nu-\mu)-(\nu^2-\mu^2)\tau/2}.
\]
It generally varies with $\tau$ even though $X_T=a$ for every already absorbed trajectory.
Thus an ordinary bridge conditioned only on $X_0=0,X_T=a$ need not be preserved.
Bridges between live endpoints and finite first-passage bridges are preserved, because
the corresponding likelihood factors are constant under those respective conditionings.

\section{Discussion}

The first-passage law fixes the absorbed component of the
entropy-projected path law, while leaving the dynamics of
forever-surviving trajectories undetermined.
Adding the measure $m$ of their asymptotic escape speeds
yields an explicit family of compatible Markov laws
$\QQ_m$.
The type-I and type-II diffusions correspond to single-speed
measures $m=c\delta_\kappa$, with $\kappa=0$ and $\kappa>0$,
respectively.
The canonical Brownian law is recovered as the particular
type-II member with $\kappa=k$.
For a given $m$, the selected law does not depend on the
constant drift of the Brownian reference.
When the terminal speed is left free, the reference drift
matters again: it selects type I if $\mu\ge0$, and type II
with $\kappa=|\mu|$ if $\mu<0$, as in the original construction.

Beyond Brownian targets, Theorem~\ref{th:classification}
shows that the mixtures $\QQ_{g,m}$, with an arbitrary
first-passage density $g$, are exactly the locally absolutely continuous laws whose
finite-horizon likelihoods depend only on $Y_T$.
Within this class, a first-passage law determines the
process if and only if it is not defective; otherwise
the remaining freedom is exactly the escape-speed measure
of the survivors.
By Proposition~\ref{prop:homogeneous-class}(iv),
the time-homogeneous members of this class are exactly
the mixtures $w\PP_\kappa+(1-w)\RR_\kappa$.
Consequently, a nonzero first-passage density $g$
admits a time-homogeneous law in this class if and only if
$g=w\,f_\kappa$ almost everywhere for some $\kappa\ge0$
and $w\in(0,1]$, and this law is then unique within class~(a).

Several distinct levels of convergence and identification
must be kept separate.
Finite-horizon projections are unique whenever their
entropy cost is finite, and, under the convergence assumptions, their local limits are the
unique laws of class~(a) of Theorem~\ref{th:classification}
with the prescribed limiting observables.
Outside this class, other laws share these observables,
even at the minimal entropy rate or with finite full
entropy (Section~\ref{sec:limits}).
Moreover, local convergence does not imply convergence
of entropy rates, as exponentially narrow terminal
windows show in \eqref{eq:excess-rate}.
Even when the entropy rates agree, the unscaled costs
may behave differently, depending on the scale and
shape of the terminal constraints.

For the Brownian target $\nu=-k<0$, the intrinsic entropy
rate
\[
\frac12\int_{[0,\infty)}(\mu+\kappa)^2m(\dd\kappa)
\]
holds for every survivor measure $m$ of mass $c$
(Theorem~\ref{th:general-rate}).
Proposition~\ref{prop:universal} supplies the matching
lower bound, which is valid for every path law with
the same survivor measure.
When the second moment is finite, dispersion of the
surviving velocities at fixed mean escape speed
generates an additional entropy rate proportional to
their conditional variance, independently of the
reference drift.

For a defective Brownian target, the selection mechanism
operates at three different entropy scales.
When $\mu>0$, type I attains the optimal linear growth
rate $c\mu^2/2$.
At the critical reference drift $\mu=0$, it attains the
optimal logarithmic growth rate $c/2$, although its
full entropy remains infinite.
When $\mu<0$, type II is the unique minimizer of a
finite full-path relative entropy.
The comparison between the mixtures $\QQ^{(3)}$ and
$\QQ^{(5)}$ further shows that differences in the survivor
dynamics, invisible at the linear entropy scale, can
become detectable at the logarithmic scale.
More generally, Remark~\ref{rem:bessel-family} shows
that, within the family of Bessel escape mixtures
of dimension $d>2$, logarithmic entropy minimization
uniquely selects dimension three, whose survivor drift
is also the only one in this family preserving the interior
Brownian bridges.

These results suggest that subleading entropy terms
may provide additional information about path laws
sharing the same asymptotic observables.
A natural question concerns the subleading behaviour
of the cost of $\QQ_{m,T}$ for diffuse $m$, for which
the mixing information in \eqref{eq:mixture-entropy}
need no longer be bounded.
Understanding how this contribution depends on the
structure of the escape-speed measure would provide
a finer description of the entropy cost of mixtures.

Extensions to other references beyond those of
Remark~\ref{rem:riccati}, such as Bessel or
Ornstein--Uhlenbeck processes, raise an analogous
classification problem.
The Brownian escape harmonics
$\psi_\kappa(x)e^{-\kappa^2t/2}$ would be replaced by
positive space--time harmonic functions of the killed
reference, whose description depends on the reference
and on the domain~\cite{BurdzySalisbury}.
Such extensions also raise the question of which
asymptotic observables are appropriate for describing
the surviving trajectories.
The entropic formulation of the Schr\"odinger
problem~\cite{Follmer88,Leonard14} provides a natural
setting for these investigations.

In conclusion, asymptotic observables constrain the dynamics and identify the path law
within the class of Theorem~\ref{th:classification}, but not in general.
Entropy projection selects compatible path laws, and finer entropy scales can reveal
dynamical differences invisible to the observables themselves.

\section*{\texorpdfstring{Statements and Declarations}{Statements and Declarations}}
\noindent\textbf{Funding.} This work was partially supported by the UK EPSRC program grant Mathematical Theory of Radiation Transport: Nuclear Technology Frontiers (MaThRad), grant number EP/W026899/2.

\noindent\textbf{Competing interests.} The authors declare no competing interests.

\noindent\textbf{Data availability.} No datasets were generated or analysed during the current
study; Fig.~\ref{fig:selection} is computed from the closed-form expressions given in the
text. Requests for further information should be sent to the corresponding author.

\noindent\textbf{Author contributions.} Both authors contributed equally to this work and approved
the final manuscript.

\end{document}